%% file: main.tex
\documentclass[10pt]{article}
\usepackage{graphicx}
\usepackage{indentfirst,csquotes}
\usepackage{titlesec}
\usepackage[title]{appendix}

\titleformat{\paragraph}
{\normalfont\normalsize\bfseries}{\theparagraph}{1em}{}
\titlespacing*{\paragraph}
{0pt}{3.25ex plus 1ex minus .2ex}{1.5ex plus .2ex}

\usepackage{graphicx} 
\usepackage{amssymb}
\usepackage{amscd}
\usepackage{amsthm}
\usepackage{amsmath}
\usepackage{hyperref}
\usepackage{cleveref}
\usepackage{mathtools}
\usepackage{xcolor}
\usepackage{tikz-cd}
\usepackage{quiver}
\usepackage{todonotes}
\usepackage{musicography}
\usepackage{enumitem}
\usepackage{appendix}
\usepackage{bm}
\usepackage{mathrsfs}

\tikzset{
    labln/.style={anchor=north, rotate=90, outer sep=.1mm}
}

\tikzset{
    labls/.style={anchor=south, rotate=90, inner sep=.5mm}
}

\theoremstyle{remark}

\theoremstyle{plain}   

\newtheorem{nul}{}[subsection]
\newtheorem{thm}[nul]{Theorem}
\newtheorem{prop}[nul]{Proposition}
\newtheorem{cor}[nul]{Corollary}
\newtheorem{lemma}[nul]{Lemma}

\newtheorem{conj}[nul]{Conjecture}
\newtheorem*{conj*}{Conjecture}
\newtheorem{defn}[nul]{Definition}
\newtheorem*{main-theorem}{Main Theorem}
\newtheorem*{thm*}{Theorem}
\newtheorem*{prop*}{Proposition}

\usepackage{keytheorems}
\usepackage{zref-clever}

\zcsetup{cap}
\newkeytheorem{theorem}[counter-format=\Alph*]
\newkeytheorem{corollary}[sibling=theorem]

\theoremstyle{remark}
\newtheorem{rem}[nul]{Remark}

\newtheorem{ques}[nul]{Question}

\newtheorem{ntn}[nul]{Notation}
\newtheorem{cnstr}[nul]{Construction}
\newtheorem*{proof-outline}{\textbf{Proof outline}}

\newcommand{\Fp}{\mathbb{F}_p}

\newcommand{\Zp}{\mathbb{Z}_p}

\newcommand{\ZZ}{\mathbb{Z}}
\newcommand{\QQ}{\mathbb{Q}}
\newcommand{\CC}{\mathbb{C}}

\newcommand{\Bh}{\hat{B}}

\newcommand{\tb}{\Tilde{b}}
\newcommand{\bv}{\widetilde{bv}}
\newcommand{\ts}{\widetilde{S}}
\newcommand{\ev}{\mathrm{ev}}
\newcommand{\gp}{\Gamma_{p}}
\newcommand{\gpp}{\Gamma_{p^2}}

\def\Einf{\mathbb{E}_{\infty}}
\def\Hinf{\mathbb{H}_{\infty}}

\title{Highly structured complex orientations are atypically $p$-typical}
\author{Eunice Sukarto}
\date{}

\begin{document}

\maketitle

\begin{abstract}
    Using the Ando-Hopkins-Rezk criterion and results of Conrad on the generalized $p$-adic gamma function, we show that $p$-typical complex orientations on nonzero $K(1)$-local ring spectra are not $\Hinf$, resolving a conjecture of Johnson-Noel. We give a bound on $n$ for which such orientations can be $\mathbb{E}_n$.
\end{abstract}

\input{body}
\input{computations}

\input{references}
\end{document}

%% file: body.tex
\section{Introduction}

For each prime $p$, the $p$-local complex cobordism spectrum $MU_{(p)}$ splits as a direct sum of suspensions of the $p$-primary Brown-Peterson spectrum $BP$, which is universal among complex oriented cohomology theories whose formal group law is $p$-typical. Quillen showed that the map $r_*: {MU_{(p)}}_*\to BP_*$ classifying the universal $p$-typical formal group law over $BP_*$ can be realized as the retraction map in a splitting
\[BP \xrightarrow{i} MU_{(p)} \xrightarrow{r} BP.\]

In an attempt to address the then open problem of whether $BP$ admits an $\Einf$-ring structure, Johnson and Noel \cite{jn10} posed the following conjecture and proved it for primes $p\leq 13$ by computer computations.
\begin{conj*}[Johnson-Noel]\label{cnj:JN}
    Suppose $f: MU_{(p)}\to R$ is a map of $\Hinf$-ring spectra satisfying:
    \begin{enumerate}
        \item[(1)] $f$ factors through Quillen's map to BP.
        \item[(2)] $R$ is Landweber exact.
    \end{enumerate}
    Then $\pi_* R$ is a $\QQ$-algebra.
\end{conj*}
Since the time the conjecture was posed, Lawson \cite{law18} has shown for $p=2$ and Senger \cite{sen22} for odd primes, that $BP$ does not admit an $\Einf$-ring structure. In fact, they show that $BP$ does not admit the structure of an $\mathbb{E}_{2(p^2+2)}$-ring and that there cannot exist a map $MU\to BP$ of $\mathbb{E}_{2p+3}$-ring spectra. In particular, Quillen's map $r$ is not $\mathbb{E}_{2p+3}$. This gives us more reason to believe that the conjecture must be true. It was also shown in \cite[Corollary 2.3]{sen22} that under the hypotheses of the conjecture, the induced formal group law on $R_*$ has height at most 2, i.e. $v_2$ is invertible in $\pi_*R/(p,v_1)$. We prove a slightly stronger version of the conjecture for all primes $p$ by reducing to height 1 and using Ando-Hopkins-Rezk's criterion for $\Einf$-maps from $MU$ to $K$-theories \cite{ahr06}.

\begin{theorem}\label{thm:main}
    If $MU_{(p)} \to R$ is an $\Hinf$-map classifying a $p$-typical formal group law, then $L_{K(h)}R\simeq 0$ for all $h\geq 1$.
\end{theorem}

\begin{rem}
    Hahn \cite{hahn22} shows that for an $\Hinf$-ring $R$, $L_{K(h)}R\simeq 0$ implies $L_{K(h+1)}R\simeq 0$. Thus, the conclusion that $L_{K(h)}R\simeq 0$ for all $h\geq 1$ is equivalent to $L_{K(1)}R\simeq 0$.
\end{rem}

An immediate consequence is that Quillen's map $r : MU_{(p)} \to BP$ is not $\Hinf$. More generally, we have the following corollary, which verifies the conjecture of Johnson and Noel.

\begin{corollary}
    In Theorem \ref{thm:main}, assume that $R$ is harmonic (i.e. $\bigoplus_{h\geq 0} K(h)$-local). For example, $R$ could be Landweber exact.\footnote{We could not find a convenient reference for the fact that a Landweber exact ring spectrum is harmonic. To prove this, one may simply follow the proof of Theorem 4.2 in \cite{rav84}, with $BP$ replaced by $R$.}
    Then $R$ is rational.
\end{corollary}



Indeed, suppose that $R$ is harmonic and that $L_{K(h)}R \simeq 0$ for all $h\geq 1$. Since $L_{K(0)}R$ is $K(h)$-acyclic for $h\geq 1$, the localization map $R\to L_{K(0)}R$ is a $\bigoplus_{h\geq 0} K(h)$-equivalence of $\bigoplus_{h\geq 0} K(h)$-local spectra, hence an equivalence, so $R$ is rational.



For an algebraically closed field $L$ of characteristic $p$, let $E_1(L)$ denote the height 1 Lubin-Tate spectrum \cite{gh04, lur18} attached to $L$. We will show in Section \ref{section:reduction} that Theorem \ref{thm:main} is in fact equivalent to the following seemingly weaker statement, whose proof is completely algebraic.
\begin{theorem}\label{thm:height1}
    Let $L$ be an algebraically closed field of characteristic $p$. Then $p$-typical orientations $MU_{(p)} \to E_1(L)$ are not $\Einf$.
\end{theorem}  


As a follow up to Theorem \ref{thm:main}, one could ask about the existence of $p$-typical $\mathbb{E}_n$-orientations. Recently, using the computations in \cite{jn10}, Carmeli-Luecke \cite{cl25} show that if $R$ is an $\Einf$-ring spectrum with $L_{K(1)}R\not \simeq 0$, then there does not exist a 2-typical $\mathbb{E}_5$-orientation on $R$, and there does not exist a $p$-typical $\mathbb{E}_{2p+3}$-orientation on $R$ for odd primes $p\leq 13$. In fact, their proof implies a stronger result, namely that the $\Einf$ assumption on $R$ can be removed. For larger primes, the proof of Theorem \ref{thm:height1} can be used to obtain a bound on $n$ for which there exist $p$-typical $\mathbb{E}_n$-orientations. Together, these give the following bound, where $d$ denote the $p$-adic valuation of the binomial difference
\[D\coloneqq \binom{3p-1}{p-1} - \binom{2p-1}{p-1}.\] 
\begin{corollary}\label{cor:en} 
    Let $R$ be a homotopy commutative ring with $L_{K(1)}R\not \simeq 0$. A complex orientation $MU_{(p)}\to R$ cannot be both $p$-typical and $\mathbb{E}_n$ for the following values of $p$ and $n$.
    \begin{itemize}
        \item $p=2$ and $n\geq 5$
        \item $2<p\leq 13$ and $n\geq 2p+3$
        \item $p>13$ and $n\geq 6p+2d-1$.
    \end{itemize}
\end{corollary}


\begin{rem}
    By Wolstenholme's theorem, if $p\geq 5$, then $d\geq 3$. Those primes for which $d\geq 4$ are called Wolstenholme’s primes, which are very rare; the only known such primes $< 10^{11}$ are 16843 and 2124679. It is a conjecture in number theory \cite[p. 387]{mci95} that there are no primes $p$ with $d\geq 5$. We will show in Lemma \ref{lem:vp-bound} that $d\leq \max\{4, \lfloor 0.08p\rfloor\}$. 
\end{rem}

\noindent
\textbf{Outline.} Our goal is to prove Theorem \ref{thm:main}, which we first reduce to Theorem \ref{thm:height1} in Section \ref{section:reduction}. The proof of Theorem \ref{thm:height1} occupies most of this paper and proceeds as follows. Ando-Hopkins-Rezk \cite{ahr06} characterize $\Einf$-maps from $MU_{(p)}$ to $E_1(L)$ as sequences $\{b_k\}_{k\geq 1}$ satisfying the generalized Kummer congruences, which we review in Section \ref{section:ahr}. In Section \ref{section:bk}, we give an explicit formula for the $b_k$'s coming from $p$-typical formal group laws for $k < (4p+4)(p-1)$. In Section \ref{section:failing_gkc}, we show, using results of Conrad on the Mahler expansion of the generalized $p$-adic gamma function \cite{con97}, that the sequences $\{b_k\}_{k\geq 1}$ coming from $p$-typical orientations fail to satisfy the conditions to be $\Einf$, thus proving Theorem \ref{thm:height1}. The idea is that the congruences can be approximated by Mahler coefficients of generalized $p$-adic gamma functions. These Mahler coefficients will satisfy the desired congruences, and the error from the approximation will be the cause of failure. Finally, we prove Corollary \ref{cor:en} in Section \ref{sec:en}, which gives an upper bound on $n$ for which $p$-typical orientations on homotopy commutative rings with nonzero $K(1)$-localization can admit an $\mathbb{E}_n$-structure.

\begin{rem}\label{rem:almost_p_typical}
    The proofs of Theorem \ref{thm:main} and Corollary \ref{cor:en} for $p> 13$ only involve terms up to degree $(3p+d)(p-1)+1$ of the logarithm of the $p$-typical formal group law, so the results still hold if we replace the condition that the map $MU_{(p)}\to R$ classifies a $p$-typical formal group law by the weaker condition that the induced logarithm is of the form
    \[\ell_F(x) = x+a_1x^p + a_2x^{p^2} + O(x^{(3p+d)(p-1)+2})\] for some $a_1\in \pi_{2(p-1)}R\otimes \QQ$ and $a_2\in \pi_{2(p^2-1)}R\otimes \QQ$.
    Note that this weakens the condition of $p$-typicality in two ways: first, it only concerns the $(3p+d)(p-1)+1$-bud of the formal group law.
    Second, it only depends on the logarithm and hence on the induced formal group law on $\pi_* R \otimes \QQ$. The results for $p\leq 13$ are given by \cite{jn10} and \cite{cl25} based on computations of certain obstructions $MC_{2(p-1)}$ ($MC_2$ and $MC_4$ for $p=2$). These also only involve terms of the logarithm up to a finite degree, in fact, up to degrees similar to above.
%
\end{rem}


\subsection*{Acknowledgement} 
This was my very first project in grad school, buried and revived multiple times that it became the last one I finished as a graduate student. I would like to thank Andrew Senger for introducing me to this problem, for helping set it up, and for many helpful conversations especially during the early stages of this project. I thank Mike Hopkins for generously sharing his insight on the Ando-Hopkins-Rezk criterion, and for encouraging me to try one more time. I thank Jit Wu Yap for listening to my complaints and pointing me in the direction of the $p$-adic gamma function, which is a key idea in solving the Kummer congruences. I would also like to thank Kush Singhal for reading a draft, and for many interesting conversations on $p$-adic measure theory which unfortunately did not make their ways into this paper.

\subsection*{AI statement}
Most of this paper was written before the age of AI. Here we list our use of AI. The proof of Proposition \ref{prop:bk} was suggested by AI as a one-kill alternative to our originally long and tedious proof (see Remark \ref{rem:bk}), which we see no added mathematical value to include here. The proof of Lemma \ref{lem:vp-bound} which gives a bound on $v_p(D)$ was also suggested by AI. Moreover, AI caught a mathematical mistake in an earlier draft, namely that we forgot to take into account the action of the Frobenius lift $\sigma$ when applying the Ando-Hopkins-Rezk criterion on general $K$-theories $E_1(L)$. Fortunately, this does not disrupt the overall flow of the paper.
In the writing of this paper, AI was used to check for errors and typos. The models used are Sol and Astra from ChatGPT Plus.

\section{Reduction to Height One}\label{section:reduction}

The goal of this section is to prove the following lemma, which, when combined with Hahn's result \cite{hahn22}, reduces Theorem \ref{thm:main} to Theorem \ref{thm:height1}.

\begin{lemma} \label{lem:reduction}
    Suppose that there exists a $p$-typical $\Hinf$-orientation $MU_{(p)} \to R$ with $L_{K(1)} R \not\simeq 0$.
    Then there exists a $p$-typical $\Einf$-orientation $MU_{(p)} \to E_1 (L)$ for some algebraically closed field $L$ of characteristic $p$.
\end{lemma}

If we start with an $\Einf$-map $MU_{(p)} \to R$ with $L_{K(1)} R \not\simeq 0$, then this is an immediate consequence of the chromatic Nullstellensatz \cite[Theorem D]{bsy22}, as pointed out by Mike Hopkins. Indeed, the Nullstellensatz implies the existence of an $\Einf$-ring map $L_{K(1)} R \to E_1 (L)$, so we may take the composition $MU_{(p)}\to R\to L_{K(1)}R\to E_1(L)$ to be our $p$-typical orientation.
Our argument is more complicated because we wish to work with the added generality of $\Hinf$-maps.


Let $K$ and $K_p$ denote complex $K$-theory and its $p$-adic completion, respectively, with
\[\pi_*K\cong \ZZ[u^{\pm 1}] \quad \quad \textrm{and} \quad \quad \pi_*K_p\cong \Zp[u^{\pm 1}],\] where $u$ is the Bott element in degree 2.
For an algebraically closed field $L$ of characteristic $p$, we denote by $E_1(L)$ the Lubin-Tate spectrum associated to $L$ and the unique formal group of height 1 over $L$. The spectrum $E_1(L)$ is naturally an $\Einf$-algebra over $E_1(\Fp) \simeq K_p$ with homotopy groups 
\[\pi_* E_1(L) = W(L)[u^{\pm1}],\] where $W(L)$ is the Witt vectors on $L$ and $u$ is a unit in degree 2, which we choose to be the image of the Bott element $u$ in $K_p$.

\begin{ntn}
If $X$ is any spectrum, define its $p$-completed $K$-homology by
\[K_*^{\vee}X \coloneqq \pi_* L_{K(1)}(K_p\otimes X) \simeq \pi_* L_{K(1)}(K\otimes X)\] 
and its degree 0 part by
\[K_0^{\vee}X \coloneqq \pi_0 L_{K(1)}(K_p\otimes X).\]
\end{ntn}

\begin{lemma}\label{lem:can-assume}
    Let $R$ be a ring spectrum. If $L_{K(1)}(K_p\otimes R) \simeq 0$, then $L_{K(1)}R\simeq 0$.
\end{lemma}

\begin{proof}
    Since \[K/p \otimes R\simeq L_{K(1)}(K_p\otimes R)/p \simeq 0,\]
    $L_{K(1)}R\simeq 0$ as $K(1)$ is a summand of $K/p$.
\end{proof}

\begin{proof}[Proof of \Cref{lem:reduction}]
Let $MU_{(p)}\to R$ be an $\Hinf$-map. We have a composite of $\Hinf$-maps
\[MU_{(p)}\to R \to L_{K(1)}R\to L_{K(1)}(K_p\otimes R),\]
where the rightmost map is induced by the unit of $K_p$. By the above lemma, we may replace $R$ by $L_{K(1)}(K_p\otimes R)$ and assume that $R$ a $K(1)$-local $\Hinf$-$K_p$-algebra. 

Since $R$ is a $K(1)$-local $\Hinf$-ring, $\pi_0R$ is naturally a $\delta$-ring \cite{hop98}. Since $R$ is nonzero and $p$-complete by assumption, there exists an algebraically closed field $L$ of characteristic $p$ and a map of rings 
\[\pi_0 R\to L.\]
Since Witt vectors are cofree $\delta$-rings \cite{joy85}, this lifts uniquely to a map
\[\pi_0 R \to W(L) = \pi_0E_1(L)\] of $\delta$-rings.

On the other hand, the map $MU_{(p)}\to R$ factors as 
\[\begin{tikzcd}
	MU_{(p)} & R \\
	{L_{K(1)}(K_p\otimes MU_{(p)})} & {L_{K(1)}(K_p\otimes R)}
	\arrow[from=1-1, to=2-1]
	\arrow[from=2-1, to=2-2]
	\arrow[from=2-2, to=1-2]
	\arrow[from=1-1, to=1-2],
\end{tikzcd}\]
where the composite $L_{K(1)}K_p\otimes MU_{(p)}\to R$ is a map of $K_p$-modules. Thus, we obtain a sequence of $\delta$-ring maps
\[K_0^{\vee} MU_{(p)}\to \pi_0R\to \pi_0E_1(L).\]
Combining \cite[Example 6.3.2]{bal22} and \cite[Theorem 6.5.1(3)]{bal22}, we see that
the map $K_0^{\vee} MU_{(p)}\to \pi_0E_1(L)$ lifts to a map
\[L_{K(1)}(K_p\otimes MU_{(p)}) \to E_1(L)\] of $\Einf$-$K_p$-algebras. Precomposing with the map from $MU_{(p)}$ gives an $\Einf$-map
\[MU_{(p)}\to E_1(L).\]

The diagram
\[\begin{tikzcd}
	MU_{(p)} & {L_{K(1)}(K_p\otimes MU_{(p)})} & R & {E_1(L)}
	\arrow[from=1-1, to=1-2]
	\arrow[from=1-2, to=1-3]
	\arrow[curve={height=-18pt}, from=1-2, to=1-4]
\end{tikzcd}\]
induces a commutative diagram on homotopy groups
\[\begin{tikzcd}
    {\pi_{2k}MU_{(p)}} & {\pi_{2k}L_{K(1)}(K_p\otimes MU_{(p)})} & {\pi_{2k} R} & {\pi_{2k}E_1(L)} \\
    & {\pi_0L_{K(1)}(K_p\otimes MU_{(p)})} & {\pi_0R} & {\pi_0E_1(L)}
    \arrow[from=1-1, to=1-2]
    \arrow[from=1-2, to=1-3]
    \arrow["{u^k}", from=2-2, to=1-2]
    \arrow[from=2-2, to=2-3]
    \arrow[from=2-3, to=2-4]
    \arrow["{u^k}", from=2-3, to=1-3]
    \arrow["{u^k}", from=2-4, to=1-4]
    \arrow[curve={height=-18pt}, from=1-2, to=1-4]
\end{tikzcd}\]
where the vertical maps are isomorphisms given by multiplication by the unit $u^k$. This diagram commutes since 
\[L_{K(1)}(K_p\otimes MU_{(p)}) \to R \quad \text{and} \quad L_{K(1)}(K_p\otimes MU_{(p)})\to E_1(L)\] are $K_p$-module maps. Inspecting the diagram, we see that if $x\in \pi_{2k} MU_{(p)}$ maps to 0 in $\pi_{2k}R$, then it maps to 0 in $\pi_{2k}E_1(L)$. Thus, if the original map $MU_{(p)}\to R$ factors through Quillen's map to $BP$, then so does the map $MU_{(p)}\to E_1(L)$.

Therefore, if $L_{K(1)}R\not \simeq 0$, an $\Hinf$-map $MU_{(p)}\to R$ factoring through Quillen's map to $BP$ induces a $p$-typical $\Einf$-orientation $MU_{(p)}\to E_1(L)$.
\end{proof}

\section{The Ando-Hopkins-Rezk Criterion}\label{section:ahr}
We are now reduced to proving Theorem \ref{thm:height1}. We review Ando-Hopkins-Rezk's \cite{ahr06} criterion for $\Einf$-maps from $MU_{(p)}$ to $K$-theories $E_1(L)$ and apply it to prove Theorem \ref{thm:height1}. Since Theorem \ref{thm:height1} has been proved for $p=2$ in \cite{jn10}, for sign convenience, throughout the rest of the paper, we will assume that $p$ is odd and not worry about the case $p=2$.

\subsection{Statement}

In this section, we briefly explain the set up in \cite[Theorem 6.1]{ahr06} and the changes arising from replacing $MString$ by $MU$ and $KO$ by $E\coloneqq E_1(L)$. 

For a formal group law $F$ over a ring $\mathcal{A}$, let $\ell_F$ and $e_F$ denote its logarithm and exponential, respectively.
\begin{defn}\label{def:bernoulli-numbers}
    The \textit{(logarithmic) Bernoulli numbers} associated to $F$ are the coefficients $b_k\in \mathcal{A}\otimes \QQ$ in the expansion
    \[\frac{x}{e_F(x)} = \exp\left(\sum_{k\geq 1}b_k \frac{x^k}{k!}\right).\]
\end{defn}

\begin{rem}
    Miller \cite{mil82} defines a similar sequence $\{\Bh_k\}$, which he calls the Bernoulli numbers associated to $F$, by
    \[\frac{x}{e_F(x)} = \sum_{k\geq 0}\Bh_k \frac{x^k}{k!}.\]
    For the usual coordinate on $\mathbb{G}_m$, the $\Bh_k$'s agree with the usual Bernoulli numbers with generating series $\frac{x}{1-e^{-x}}$ \cite[Example 1.2 (c)]{mil82}. In this case, $b_1=B_1$ and $b_k=-\frac{B_k}{k}$ for $k>1$.
\end{rem}

\begin{defn}
    For an algebraically closed field L of characteristic $p$, let $A(L)$ be the set of polynomials
    \[h(x) = \sum_{k\geq 1}a_k x^k\in (W(L)\otimes \QQ)[x]\] such that \[h(c)\in W(L)\] for all $c\in \Zp^\times$. 
\end{defn}

\begin{defn}\label{def:gkc}\cite[Definition 9.6]{ahr06}
    We say that a sequence $\{z_k\}_{k\geq 1}\in \prod_{k\geq 1} W(L)\otimes \QQ$ satisfies the \textit{generalized Kummer congruences} if for all \[h(x) = \sum_{k\geq 1}a_k x^k \in A(L),\] we have \[\sum_{k\geq 1}a_k z_k\in W(L).\]
\end{defn}

We will only need the following weaker version of \cite[Theorem 6.1]{ahr06}:
\begin{thm}[{{\cite[Theorem 6.1]{ahr06}}}] \label{thm:ahr_weak}
    Let $E=E_1(L)$ for some algebraically closed field $L$ of characteristic $p$. Let $\alpha \in \pi_0 \Einf(MU,E)$ be an $\Einf$-orientation and $\{b_k\}_{k\geq 1}$ the Bernoulli numbers associated to its formal group law. 
    Then, for each $c\in \Zp^{\times}$, the sequence 
    \begin{equation}\label{eq:seq}
        \{(-1)^k(1-c^k)(1-p^{k-1}\sigma)b_k\}_{k\geq 1}
    \end{equation} 
    satisfies the generalized Kummer congruences, where $\sigma$ denotes the lift of Frobenius on $E_0=W(L)$.
\end{thm}

The proof of Theorem \ref{thm:ahr_weak} follows from \cite{ahr06} with $MString$ and $KO$ replaced by $MU$ and $E$. We give an outline of their proof and explain the changes needed below.

\subsection{The characteristic series}

To prove Theorem \ref{thm:ahr_weak}, \cite{ahr06} shows that the (logarithmic) Bernoulli numbers are related to a sequence obtained geometrically from an $\Einf$-orientation.

Let $bu= \tau_{\geq 2}K$, so $\Omega^{\infty} bu\simeq BU$. Note that this notation differs from \cite{ahr06}, where $bu$ there is used to denote $\tau_{\geq 0}K$. For $i:gl_1S \to X$ a spectrum under $gl_1S$, consider the diagram
\[\begin{tikzcd}
	{\Sigma^{-1}bu} & {gl_1S} & C & bu \\
	& {X}
	\arrow["j", from=1-1, to=1-2]
	\arrow["\pi", from=1-2, to=1-3]
	\arrow[from=1-3, to=1-4]
	\arrow["i"', from=1-2, to=2-2]
	\arrow[dashed, from=1-3, to=2-2]
\end{tikzcd}\]
where $j$ is the $J$-homomorphism and $C$ its cofiber, making the top row a cofiber sequence.

\begin{defn}
If $i:gl_1S\to X$ is a spectrum under $gl_1S$, let $\mathrm{\textbf{A}}(X)$ be the fiber of $\mathrm{Map}(C,X) \to \mathrm{Map} (gl_1 S, X)$ over $i$.
\end{defn}

If $i : gl_1 S \to X$ is the unit map $gl_1 S \to gl_1 R$ of an $\Einf$-ring spectrum $R$, there is an equivalence of spaces \[\mathrm{\textbf{A}}(gl_1R)\simeq \mathrm{Map}_{\Einf} (MU,R).\]

\begin{cnstr}
Since $gl_1S\otimes \QQ$ is contractible \cite[Corollary 3.5]{ahr06}, we have 
\[\pi_0 \mathrm{\textbf{A}}(X_{\QQ}) \cong [C,X_{\QQ}] \cong [bu, X_{\QQ}].\] 
As in \cite[(5.10)]{ahr06}, there is a natural isomorphism
\[s:[bu, X_{\QQ}] \cong  \prod_{k\geq 1} \pi_{2k}X\otimes \QQ\] given by sending a map $f:bu\to X_{\QQ}$ to the sequence $s(f)$ defined by
\[s(f)_k = f_* u^k \in \pi_{2k}X\otimes \QQ,\]
where $\pi_*bu = u\ZZ[u]$ with $u$ the Bott element in degree 2.
\end{cnstr}

\begin{defn}
The characteristic map \cite[Definition 5.11]{ahr06} of $X$ is the composite
\[b': \pi_0 \mathrm{\textbf{A}}(X) \to \pi_0 \mathrm{\textbf{A}}(X_{\QQ})\cong [bu, X_{\QQ}]\xrightarrow{s} \prod_{k\geq 1} \pi_{2k}X\otimes \QQ.\]
\end{defn}

For $X=gl_1R$, the characteristic map
\[b': \pi_0 \mathrm{Map}_{\Einf} (MU,R)\to \prod_{k\geq 1} \pi_{2k}R\otimes \QQ.\]
associates to each $\Einf$-orientation $MU\to R$ a characteristic series $\{b'_k\}_{k\geq 1}$.
Let $\{b_k\}_{k \geq 1}$ denote the Bernoulli numbers of \ref{def:bernoulli-numbers}.
Then, \cite[Proposition 3.18]{ahr06} says that these two sequences agree up to signs.
\begin{prop}[{\cite[Proposition 3.18]{ahr06}}]\label{prop:bktilde}
    Let $MU\to R$ be an $\Einf$-orientation with Bernoulli numbers $\{b_k\}_{k\geq 1}$ and  characteristic series $\{b_k'\}_{k\geq 1}$. Then,
    \[b_k'=(-1)^kb_k.\]
\end{prop}

If $R=E$, then $b_k$ and $b_k'$ are elements in $\pi_{2k}E\otimes \QQ\cong W(L)\otimes \QQ$.

\subsection{Verifying the generalized Kummer congruences}
To prove that the sequence $\{(-1)^k(1-c^k)(1-p^{k-1}\sigma)b_k\}_{k \geq 1}$ corresponding to an $\Einf$-orientation on $E$ satisfies the generalized Kummer congruences for all $c \in \ZZ_p ^\times$, we will follow \cite[(7.8)]{ahr06} and use the Adams conjecture and Rezk logarithm to produce a map $K_p \to E$ which sends $u^k$ to $(-1)^k (1-c^k)(1-p^{k-1}\sigma)b_k$.
The result is then a consequence of a general fact about maps $K_p \to E$.

\begin{cnstr}
All spectra in this construction are implicitly $p$-completed. For each $c\in \Zp^{\times}$, 
the solution to the unstable Adams conjecture \cite[p. 70]{sul74} implies that the composite along the top row of
\[\begin{tikzcd}
	BU && BU & {BGL_1S} \\
	&& {\Omega^{\infty}C}
	\arrow["{\Omega^{\infty}(1-\psi^c)}", from=1-1, to=1-3]
	\arrow["0", curve={height=-30pt}, from=1-1, to=1-4]
	\arrow["{B_c}"', dashed, from=1-1, to=2-3]
	\arrow["{\Omega^{\infty}\Sigma j}", from=1-3, to=1-4]
	\arrow[from=2-3, to=1-3]
\end{tikzcd}\]
is null, thus $\Omega^{\infty}(1-\psi^c)$ factors through a map $B_c$ to the fiber $\Omega^{\infty}C$ of the $J$-homomorphism.
Applying the Bousfield-Kuhn functor to this diagram gives the commutative diagram
\[\begin{tikzcd}
	{K_p} && {K_p} & {L_{K(1)}bgl_1S} \\
	&& {L_{K(1)}C}
	\arrow["{1-\psi^c}", from=1-1, to=1-3]
	\arrow["0", curve={height=-30pt}, from=1-1, to=1-4]
	\arrow["{\Phi B_c}"', dashed, from=1-1, to=2-3]
	\arrow["\Sigma j", from=1-3, to=1-4]
	\arrow[from=2-3, to=1-3]
\end{tikzcd}.\]
\end{cnstr}

\begin{proof} [{{Proof of Theorem \ref{thm:ahr_weak}}}]
For $R$ an $\Einf$-ring, let 
\[\ell_1: L_{K(1)}gl_1R \to L_{K(1)}R\] denote the Rezk logarithm \cite{Rez06}.
Given an $\Einf$-orientation $MU \to R$, there are maps $\alpha$ and $\beta$ making the following diagram commute:
\begin{equation}\label{ahr-diagram}
    \begin{tikzcd}
    	K_p & K_p \\
    	L_{K(1)}C & K_p \\
    	{L_{K(1)}gl_1R} & {(L_{K(1)}gl_1R)\otimes \QQ} \\
    	{L_{K(1)}R} & {(L_{K(1)}R)\otimes \QQ} 
    	\arrow["{1-\psi^c}", from=1-1, to=1-2]
    	\arrow["{\Phi B_c}"', from=1-1, to=2-1]
    	\arrow[equal, from=1-2, to=2-2]
    	\arrow[from=2-1, to=2-2]
    	\arrow["\alpha"', dashed, from=2-1, to=3-1]
    	\arrow["\beta", dashed, from=2-2, to=3-2]
    	\arrow[from=3-1, to=3-2]
    	\arrow[from=4-1, to=4-2]
    	\arrow["{\ell_1}"', "\sim" labln, from=3-1, to=4-1]
    	\arrow["{\ell_1}", "\sim" labls, from=3-2, to=4-2]
    \end{tikzcd}
\end{equation}
Examining the left column, we see that the composite
\[\pi_0 \mathrm{Map}_{\Einf}(MU,R) \cong \pi_0 \mathrm{\textbf{A}}(gl_1R)\to [L_{K(1)}C,L_{K(1)}gl_1R]\to [K_p,L_{K(1)}R]\]
sends an $E_{\infty}$-orientation with induced $\alpha: L_{K(1)}C\to L_{K(1)}gl_1R$ to $\ell_1 \alpha \Phi B_c$. By definition, $\{b'_k(\alpha)\}_{k\geq 1}$ is the sequence
\[\{b'_k(\alpha) = \pi_{2k}\beta\}_{k\geq 1}\in \prod_{k\geq 1}\pi_{2k}\left(gl_1R\otimes \QQ\right) \cong \prod_{k\geq 1}\pi_{2k}R\otimes \QQ,\] so it follows from the diagram (\ref{ahr-diagram}), $\psi^c (u^k) = c^ku^k$, and the formula for the Rezk logarithm in \cite[Example 4.6]{ahr06} that
\begin{equation*}
    \pi_{2k}(\ell_1 \alpha b_c) = \left(1-\frac{1}{p}\psi_R\right)(1-c^k)b'_k(\alpha) = (-1)^k \left(1-\frac{1}{p}\psi_R\right)(1-c^k)b_k(\alpha),
\end{equation*}
where $\psi_R$ is the $p$th Adams operation on $L_{K(1)}R$.
If $R=E$, then $\psi_E (au^k) = p^k\sigma(a)u^k$, so
\[\pi_{2k}(\ell_1 \alpha b_c) = (1-c^k)(1-p^{k-1}\sigma)b'_k(\alpha) = (-1)^k (1-c^k)(1-p^{k-1}\sigma)b_k(\alpha).\]

As in \cite[Proposition 9.7]{ahr06}, we may identify the image of the map
\[[K_p, E] \to \prod_{k \geq 1} W(L) \otimes \QQ\]
sending $f$ to $\{\pi_{2k} f\}_{k \geq 1}$ with those sequences which satisfy the generalized Kummer congruences.

We conclude by noting that $\{(-1)^k (1-c^k)(1-p^{k-1}\sigma)b_k(\alpha)\}_{k \geq 1}$ lies in the image of this map when $b_k (\alpha)$ are the (logarithmic) Bernoulli numbers associated to an $\Einf$-orientation on $E$.
%
%
\end{proof}

\section{Computing the Bernoulli numbers}\label{section:bk}
Given a $p$-typical formal group law with logarithm \[\ell_F(x) = x + \sum_{k\geq 1}\ell_k x^{p^k},\] our goal in this section is to give an explicit formula for the (logarithmic) Bernoulli numbers $b_k$ in the range $k<(4p+4)(p-1)$.

\begin{defn}
    For $i\geq 1$ and $a\in \ZZ_+$, let 
    
    \[b_i(a)=(-1)^{a-i}\frac{((a-i+1)p-1)!}{(a-(i-1)(p+1))!(i-1)!}\ell_1^{a-(i-1)(p+1)} \ell_2^{i-1}
    \]
    if $a\geq (i-1)(p+1)$ and $0$ otherwise. Let $b(a) =b_1(a)+b_2(a)+b_3(a)+b_4(a)$.
\end{defn}
Here $n!/m!$ is interpreted as $n(n-1)\cdots(m+1)$.

\begin{prop}\label{prop:bk}
    If $k$ is not divisible by $p-1$, then $b_k=0$. If $p\geq 5$ and $a<4p+4$, then
    \[b_{a(p-1)} = b(a).\]
\end{prop}
We set $p\geq 5$ so that $\ell_3$ does not appear in the formula for $b_k$ in this range.
\begin{rem}
Since we assume that $p > 2$, the fact that $b_k = 0$ if $k$ is not divisible by $p-1$ implies that the sign appearing in Proposition \ref{prop:bktilde} will not affect the calculations in \Cref{section:failing_gkc}.
\end{rem}

We will prove Proposition \ref{prop:bk} using the Lagrange-Bürmann formula \cite{wiki_lagrange}.
\begin{thm}[Lagrange-Bürmann]
    Let $f(t) = \frac{t}{\phi(t)}$ for some analytic function $\phi$ with $\phi(0)\neq 0$. Let $g$ be the compositional inverse of $f$. Then, for any analytic function $H$,
    \[[x^k]H(g(x)) = \frac{1}{k} [t^{k-1}]\left(H'(t)\phi(t)^k\right)\]
    where $[x^m]$ is the operator which extracts the coefficient of $x^m$ in the Taylor series expansion of a function.
\end{thm}

\begin{proof}[Proof of Proposition \ref{prop:bk}]
    Recall (Definition \ref{def:bernoulli-numbers}) that 
    \[\frac{x}{e_F(x)} = \exp \left(\sum_{k\geq 1}b_k \frac{x^k}{k!}\right).\]
    Taking logarithm on both sides gives
    \[\log \frac{x}{e_F(x)} = \sum_{k\geq 1} b_k\frac{x^k}{k!}.\]
    Let $q(t) = \ell_F(t)/t$ and $H(t) = \log q(t)$, so 
    \[H(e_F(x))=\log \frac{x}{e_F(x)}.\]
    By the Lagrange-Bürmann formula, 
    \begin{equation}\label{eq:lagrange-burmann}
        \begin{aligned}
        [x^k]H(e_F(x)) &= \frac{1}{k}[t^{k-1}]\left(H'(t)\left(\frac{t}{\ell_F(t)}\right)^k\right) = \frac{1}{k}[t^{k-1}]\left(\frac{q'(t)}{q(t)^{k+1}}\right) = -\frac{1}{k^2}[t^{k-1}]\left(q(t)^{-k}\right)'\\
        &= -\frac{1}{k}[t^k]q(t)^{-k},
        \end{aligned}
    \end{equation}
    so 
    \[b_k = k![x^k]H(e_F(x)) = -(k-1)![t^k]q(t)^{-k}.\]
    Since $q(t) = 1 + \ell_1t^{p-1} + \ell_2t^{p^2-1} + \ell_3t^{p^3-1}+\cdots$, $q(t)^{-k}$ only has nonzero terms for powers of $t$ divisible by $p-1$, $b_k=0$ if $k$ is not divisible by $p-1$. 

    Let $k=a(p-1)$ with $a<4p+4$. Since $q(t)^{-k}\equiv (1+\ell_1t^{p-1} + \ell_2t^{(p+1)(p-1)})^{-k}\mod t^{k+1}$ and $a=(a-j(p+1))+j(p+1)$, the negative binomial expansion gives
    \begin{align*}
        b_{a(p-1)} &= -(a(p-1)-1)!\sum_{j=0}^3 (-1)^{a-jp}\frac{\left(a(p-1)+a-j(p+1) + j-1 \right)!}{(a(p-1)-1)!(a-j(p+1))!j!} \ell_1^{a-j(p+1)}\ell_2^j\\
        &= \sum_{j=0}^3 (-1)^{a+j-1} \frac{((a-j)p-1)!}{(a-j(p+1))!j!} \ell_1^{a-j(p+1)}\ell_2^j
    \end{align*}
    as claimed, where the term $b_i(a)$ corresponds to the $j=i-1$ summand.
\end{proof}

\begin{rem}\label{rem:bk}
    We originally had a long and tedious proof using the usual Lagrange inversion formula and a trick in \cite{elk}, with many repeated calculations using the fact that $[t^k]h = \frac{1}{k}[t^{k-1}]h'$. The proof above using the Lagrange-Bürmann formula was suggested by Chatgpt, which essentially boils down to the same key argument as our original proof, which is the last step in (\ref{eq:lagrange-burmann}). 
\end{rem}

\section{Failing the Generalized Kummer Congruences}\label{section:failing_gkc}

In this section, we will prove Theorem \ref{thm:height1} by showing that the formulae of Proposition \ref{prop:bk} are incompatible with the requirement that the sequence $\{(-1)^k(1-c^k)(1-p^{k-1}\sigma)b_k\}_{k \geq 1}$ (\ref{eq:seq}) satisfies the generalized Kummer congruences for $c = (1-p)^{1/(p-1)} \in \Zp^\times$.

\begin{thm} \label{thm:gkc-fail}
    Let $p\geq 11$. Let $L$ be an algebraically closed field of characteristic $p$ and let $v_1 \in W(L)^\times$ and $v_2\in W(L)$.
    Let $\{b_k\}_{\geq 1}$ denote a sequence of elements of $W(L) \otimes \QQ$ that satisfy the formula of Proposition \ref{prop:bk}.
    Then the sequence
    \begin{equation}\label{eq:seq2}
        \{(-1)^k (1-(1-p)^{k/(p-1)})(1-p^{k-1}\sigma)b_k\}_{k \geq 1}
    \end{equation}
    cannot satisfy the generalized Kummer congruences.
\end{thm}

Letting $v_1$ and $v_2$ be the Hazewinkel generators defined by 
\[\ell_1=\frac{v_1}{p},\ \ell_2=\frac{v_1^{p+1}+pv_2}{p^2},\]
Theorem \ref{thm:gkc-fail} together with Theorem \ref{thm:ahr_weak} and \cite[Theorem 1.3]{jn10} for small primes $p\leq 13$ give Theorem \ref{thm:height1}.

To prove Theorem \ref{thm:gkc-fail}, we distinguish two cases.
If $v_1 \not \equiv 1 \mod p$, we show that $\{(-1)^k(1-c^k)(1-p^{k-1}\sigma)b_k\}_{k \geq 1}$ fails to satisfy the usual Kummer congruences, which are a consequence of the geneneralized Kummer congruences \cite[Example 9.8]{ahr06}.
Our argument in the case that $v_1 \equiv 1 \mod p$ is significantly more involved, using results of Conrad on the Mahler expansion of the generalized $p$-adic Gamma function \cite{con97}.


\subsection{The case $v_1 \not \equiv 1\mod p$}

If $v_1\not \equiv 1\mod p$, we show that the sequence $\{(-1)^k(1-c^k)(1-p^{k-1}\sigma)b_k\}_{k\geq 1}$ fails the ``usual" Kummer congruences, i.e. the congruences of \cite[Example 9.8]{ahr06}. In particular, it must fail the generalized Kummer congruences.

\begin{prop}\label{prop:v1-not-1}
    Let $n=p-1$, $m=2(p-1)$, and $c=(1-p)^{1/(p-1)}$, and suppose that $v_1 \not \equiv 1 \mod p$. Then
    \[(1-c^n)(1-p^{n-1}\sigma)b_n \not \equiv (1-c^m)(1-p^{m-1}\sigma)b_m\mod p.\]
    In particular, the sequence (\ref{eq:seq2}) cannot satisfy the congruences associated to the polynomial 
    \[\frac{x^{p-1}(x^{p-1}-1)}{p}\in A(L).\]
\end{prop}

\begin{proof}
    Since $(1-c^{p-1})b_{p-1}$ is a $p$-adic integer, the left hand side is congruent to 
    \begin{align*}
        (1-c^{p-1})b_{p-1} &\equiv (1-(1-p))(p-1)!\frac{v_1}{p}\\
        &\equiv (p-1)!v_1\\
        &\equiv -v_1\mod p.
    \end{align*}

    Similarly, since $(1-c^{2(p-1)})b_{2(p-1)}$ is a $p$-adic integer, the right hand side is congruent to 
    \begin{align*}
        (1-c^{2(p-1)})b_{2(p-1)} &\equiv -(1-(1-p)^2)\frac{(2p-1)!}{2!}\frac{v_1^2}{p^2}\\
        &\equiv -2p\cdot \frac{(2p-1)!}{2!}\frac{v_1^2}{p^2}\\
        &\equiv -(2p-1)\ldots (p+1)(p-1)!v_1^2\\
        &\equiv -v_1^2\mod p.
    \end{align*}

    Since $v_1$ is a unit, the LHS can only be congruent to the RHS mod $p$ if $v_1\equiv 1\mod p$.
\end{proof}

\subsection{The case $v_1\equiv 1\mod p$}

The case $v_1\equiv 1\mod p$ is more involved. We will show the following which, together with Proposition \ref{prop:v1-not-1}, implies Theorem \ref{thm:gkc-fail}. Since primes $p\leq 13$ have been taken care of in \cite{jn10}, we may ignore small primes whenever convenient.
\begin{prop}\label{prop:v1-1}
    Let $p\geq 11$. If $v_1\equiv 1\mod p$, the sequence (\ref{eq:seq2}) cannot satisfy the congruences associated to the polynomials
    \[x^{p-1}\left(\frac{x^{p-1}-1}{p}\right)^m\in A(L)\]
    simultaneously for all $m\leq 3p+d-1$, where $d$ is the $p$-adic valuation of the binomial difference
    \[D=\binom{3p-1}{p-1} - \binom{2p-1}{p-1}.\]
\end{prop}
In Lemma \ref{lem:vp-bound}, we will show that $d\leq \max\{4, \lfloor 0.08p \rfloor\}\leq p-5$, so it suffices to consider $m\leq 4p-6$.

Since $b_k$ is only nonzero if $p-1\mid k$ and $b(a)=b_{a(p-1)}$ (Proposition \ref{prop:bk}), proving the Proposition above is equivalent to showing that the sequence 
\begin{equation}\label{eq:seq3}
    \{c(a)\}_{a\geq 1}:=\{(1-(1-p)^a)(1-p^{a(p-1)-1}\sigma)b(a)\}_{a\geq 1}    
\end{equation}
cannot satisfy the congruences associated to the polynomial $xe_1^m$ simultaneously for all $m\leq 3p+d-1$ where $e_1(x):=\frac{x-1}{p}$. In other words, it cannot be the case that
\begin{equation}\label{eq:sum}
    \sum_{a=0}^m (-1)^{m-a} \binom{m}{a} c(a+1) \equiv 0\mod p^m
\end{equation} 
simultaneously for all $m\leq 3p+d-1$.

\begin{rem}\label{rem:idea}
    The sequence $\{c(a)\}_{a\geq 1}$ is defined for all positive integers $a\in \ZZ^+$. If $\{c(a)\}_{a\geq 1}$ extends to a continuous function $f(x)$ on $\ZZ_p$, then the sum in (\ref{eq:sum}) is the $m$th Mahler coefficient of $f$.
    The idea is that $b(a)$, hence $c(a)$, can be approximated by (some variation of) the generalized $p$-adic gamma function, so the sum in (\ref{eq:sum}) is equal to a Mahler coefficient of (some variation of) the generalized $p$-adic gamma function plus error terms. Conrad shows that the generalized $p$-adic gamma function has strong convergence properties, so its Mahler coefficient is highly divisible by $p$. Thus, the error terms are the cause of failure of (\ref{eq:sum}). 
\end{rem}

The rest of this section will be devoted to proving Proposition \ref{prop:v1-1}. We first recall the generalized $p$-adic gamma function and Mahler coefficients in Section \ref{sec:gamma}. We then give a proof outline for Proposition \ref{prop:v1-1} in Section \ref{sec:setup}. In Section \ref{sec:bk-approx}, we approximate the $b(a)$'s by (generalized) $p$-adic gamma functions. This allows us to write the sum in (\ref{eq:sum}) as a Mahler coefficient plus error terms. In Section \ref{sec:mahler}, we show that these Mahler coefficients are congruent to a large power of $p$. We compute the error terms in Section \ref{sec:error}. Finally, in Section \ref{sec:failure}, we show that all these error terms cannot simultaneously vanish.

Throughout this section, we set the following notation.

%% file: computations.tex
\begin{ntn}\label{ntn:basic}
    \quad
    \begin{itemize}
        \item $w=v_1+pv_2v_1^{-p}$
        \item $s=\frac{w-\sigma(v_1)}{p}$
        \item We denote elements of $\ZZ^+$ by $a$ and elements of $\Zp$ by $x$. 
        \item $v_p=p$-adic valuation
        \item $\Gamma_p=$ p-adic gamma function 
        \item $\Gamma_{p^s}=$ generalized p-adic gamma function for $s$ where $1\leq s\leq \infty$
        \item $c_m(f) =$ $m$th Mahler coefficient of $f$ where $f$ is a function $\Zp\to W(L)$
        \item $\gamma_p(m) =$ $m$th Mahler coefficient of $\Gamma_p(x)$
        \item $\gamma_{p^s}(m) =$ $m$th Mahler coefficient of $\Gamma_{p^s}(x)$
        \item $\ev_m(f) = f(m)$, we will omit the $f$ and write $\ev_m$ if the function under consideration is clear.  
        \item We compile a list of values in Appendix \ref{sec:list-of-values} used as inputs in our computations.
    \end{itemize}
\end{ntn}

\subsubsection{Generalized $p$-adic Gamma functions and Mahler coefficients}\label{sec:gamma}

\paragraph{Generalized $p$-adic Gamma functions}
For $a$ a positive integer, the $p$-adic Gamma function \cite[Section 1.3, p. 10]{con97} is defined by
\[\Gamma_p(a) \stackrel{\textrm{def}}{=} (-1)^a \prod_{\substack{0< i<a\\p\nmid i}}i.\] 
Since the positive integers are dense in $\Zp$, the $p$-adic gamma function extends uniquely to a continuous function on $\Zp$, also denoted by $\Gamma_p$.
For $1\leq s\leq \infty$, Conrad \cite[Section 3.1, p.103-104]{con97} defines the generalized $p$-adic Gamma function $\Gamma_{p^s}$ by
\begin{equation}\label{eq:generalized-gamma}
    \sum_{n\geq 0} (-1)^{n+1} \frac{\Gamma_{p^s}(n+1)}{n!}X^n = (1+X+\cdots + X^{p-1})e^{-X}e^{\left(X+X^p/p+X^{p^2}/p^2+\cdots + X^{p^s}/p^s\right)}.
\end{equation}
The generalized $p$-adic gamma function $\Gamma_{p^s}$ is a continuous function $\Zp\to \Zp$ and recovers the usual $p$-adic Gamma function when $s=1$. For integers $1\leq a<p^s$, $\Gamma_{p^s}$, $\Gamma_{p^s}$ agrees with $\Gamma_{p^{\infty}}$. An explicit formula for $\Gamma_{p^s}$ is given in \cite[p.113]{con97}. As $s\to \infty$, $\Gamma_{p^s}$ converges to $\Gamma_{p^{\infty}}$ uniformly on $\Zp$ \cite[Thm 3.10]{con97}.

\paragraph{Mahler expansions}
Mahler shows that any continuous function $f:\Zp\to W(L)\otimes \QQ$ can be written uniquely as
\[f(x) = \sum_{m\geq 0} c_m \binom{x}{m},\]
where
\begin{equation}\label{eq:mahler_coeff}
    c_m = \sum_{k=0}^m (-1)^{m-k} \binom{m}{k} f(k)
\end{equation}
is the $m$th Mahler coefficient.

\begin{lemma}[{\cite[Section 1.4]{con97}}]\label{lem:mahler-diff}
    Let $\Delta f (x) = f(x+1)-f(x)$. Then
    \[c_{m+1}(f) = c_m (\Delta f).\]
\end{lemma}

Since the generalized $p$-adic gamma functions are continous functions on $\Zp$, they have Mahler expansions 
\begin{equation*}
    \Gamma_{p^s}(x) = \sum_{m\geq 0}\gamma_{p^s}(m) \binom{x}{m}.
\end{equation*}
Conrad's thesis \cite{con97} bounds the $p$-adic valuations of the Mahler coefficients $\gamma_{p^s}$. As $s$ increases, the Mahler coefficients of $\Gamma_{p^s}$ converge faster.

\subsubsection{Proof outline}\label{sec:setup}
To prove Proposition \ref{prop:v1-1}, we need to show that a sequence $\{b_k\}_{\geq 1}$ which satisfies the formula of \ref{prop:bk} with $v_1\equiv 1\mod p$ cannot satisfy the congruence (\ref{eq:sum}) simultaneously for all $m$. We will consider the cases $m=2p-1$ and $3p\leq m\leq 4p-6$.
We first break down the sum in (\ref{eq:sum}) into more manageable pieces. Expanding the $1-(1-p)^a$ factor, the sum in (\ref{eq:sum}) is equal to
\begin{equation}\label{eq:sum-breakdown}
    \sum_{j= 1}^{\infty} (-1)^{j+1}S_m(j)\equiv \sum_{j= 1}^{m+1} (-1)^{j+1}S_m(j)\mod p^m
\end{equation}
where
\[S_m(j) = p^j\sum_{a=0}^m (-1)^{m-a} \binom{m}{a} \binom{a+1}{j} (1-p^{(a+1)(p-1)-1}\sigma)b(a+1).\]
Since $p^{(a+1)(p-1)-1}$ is only nonzero mod $p^m$ for small values of $a$, we will consider it separately and deal with it by hand. Removing the $p^{(a+1)(p-1)-1}$ factor, let
\[S_m'(j) = p^j\sum_{a=0}^m (-1)^{m-a} \binom{m}{a} \binom{a+1}{j} b(a+1).\]
$S_m'(j)$ resembles the Mahler coefficient formula (\ref{eq:mahler_coeff}), except that $b(a+1)$ does not extend to a continuous function on $\Zp$. We will show in Lemma \ref{lem:bbv} that there is a function $\bv(x)$ which approximates $b(a)$ such that $x\bv(x)$ is a continuous function on $\Zp$, so we define
\[\ts_m(j) = p^j\sum_{a=0}^m (-1)^{m-a} \binom{m}{a} \binom{a+1}{j} \bv(a+1).\]
Thus,
\begin{equation*}
    \ts_m(j) = c_mp^j\binom{x+1}{j} \bv(x+1)
\end{equation*}
is an approximation of $S_m'(j)$ and the Mahler coefficient
\begin{equation}\label{eq:sum-function}
    \sum_{j=1}^{m+1} (-1)^{j+1} \ts_m(j)\equiv  c_m \left((1-(1-p)^{x+1})\bv(x+1)\right)\mod p^m
\end{equation}
is an approximation of the sum in (\ref{eq:sum}) ignoring the $p^{(a+1)(p-1)-1}$ factor.
As mentioned in Remark \ref{rem:idea}, we should think of $\ts_m(j)$ as the ideal thing where all the congruences hold, and $S_m(j)$ and $S_m'(j)$ as falling short of it. 

To prove Proposition \ref{prop:v1-1}, in Section \ref{sec:mahler}, we will show that the Mahler coefficient (\ref{eq:sum-function}) is $0 \mod p^m$. The sum in (\ref{eq:sum}) differ from this by ``error terms"
\begin{equation}\label{eq:error-terms}
    E_m\coloneqq(\ref{eq:sum-breakdown})-(\ref{eq:sum-function}),
\end{equation}
which we compute in Section \ref{sec:error}.
In Section \ref{sec:failure}, we will show that these error terms, hence (\ref{eq:sum}), cannot be $0\mod p^m$ simultaneously for all $m$. 

We separate both the Mahler coefficients and error terms computations into 2 cases, $m=2p-1$ and $3p\leq m\leq 4p-6$. Forcing the error terms $E_{2p-1}$ to vanish mod $p^{2p-1}$ will impose a restriction on $v_p(s)$. With this restriction, for $3p\leq m\leq 4p-6$, the error terms $E_m$ involve the binomial difference
\[D = \binom{3p-1}{p-1} - \binom{2p-1}{p-1}.\]
By comparing $p$-adic valuations, we will show that it is impossible for $E_m$ to be $0\mod p^m$ simultaneously for all $m\leq 3p+v_p(D)-1$. In Lemma \ref{lem:vp-bound}, we give an upper bound on $v_p(D)$. Thus, considering values of $m$ up to $\max \{3p+3, 3p+\lfloor 0.08p\rfloor -1\}$ gives the desired conclusion.

\begin{rem}
    If the conjecture \cite{mci95} that $v_p(D)<5$ is true, it would suffice to consider values of $m$ up to $3p+3$.
\end{rem}

\subsubsection{Approximations by $p$-adic Gamma functions}\label{sec:bk-approx}
In this section, we approximate the $b(a)$'s by (generalized) $p$-adic gamma functions.
We first give an approximation by the $p$-adic gamma function.

\begin{defn}\label{def:tbi}
For $i\in \ZZ^+$, let
\begin{align*}
    \tb_i(x) &= -\frac{(x-i)!}{(x-(i-1)(p+1))!(i-1)!} p^{(i-1)p-2i+1} \Gamma_p((x-i+1)p)\\
    \bv_i(x) &= v_1^{x-(i-1)(p+1)} (v_1^{p+1} + pv_2)^{i-1} \tb_i(x),
\end{align*}
and let
\begin{align*}
    \tb(x) &= \tb_1(x)+\tb_2(x)+\tb_3(x)+\tb_4(x)\\
    \bv(x) &= \bv_1(x)+\bv_2(x)+\bv_3(x)+\bv_4(x).
\end{align*}
Then
\begin{align}\label{eq:bv-in-terms-of-tb}
    \bv(x) = v_1^{x}\tb_1(x) + v_1^{x-1}w\tb_2(x) + v_1^{x-2}w^2\tb_3(x) + v_1^{x-3}w^3\tb_4(x).
\end{align}
\end{defn}
Note the use of $x$ instead of $a$ to denote a $p$-adic integer (Notation \ref{ntn:basic}). 

\begin{lemma}\label{lem:bbv}
    The functions $x\bv_1$ and $\bv_i$ for $i>1$ are continuous functions on $\Zp$ which approximate $b_i$ in the sense that for $a<4p+4$,
    \begin{align*}
        b_1(a) &= \bv_1(a) \\
        b_2(a) &= \bv_2(a) \quad \textrm{if $a\neq 1$}\\
        b_3(a) &= \bv_3(a) \quad \textrm{if $a\neq 1,2$}\\
        b_4(a) &= \bv_4(a) \quad \textrm{if $a\neq 1,2,3$}\\
        b(a) &= \bv(a) \quad \textrm{if $a\neq 1,2,3$}.
    \end{align*}
    In particular, if $a=1,\cdots, i-1$, $b_i(a)=0$ while $\bv_i(a)$ is nonzero.
\end{lemma}

Thus, except at a few points, the $b_i$'s can be written in terms of the $p$-adic gamma function. The $\tb_i$'s are simplified versions of the $\bv_i$'s without taking $v_1$ and $v_2$ into account.

We record below the $p$-adic valuations of the $\tb_i$'s.

\begin{lemma}\label{lem:order-bound}
For $x\in \Zp$, if $\tb_i(x)\neq 0$, then
\begin{align*}
    v_p(\tb_1(x)) &= -1-v_p(x) \\
    v_p(\tb_i(x)) &\geq (i-1)p-i-1-v_p((i-1)!) & \text{if } i>1.
\end{align*}
In particular, if $i=1$ and $x\in \ZZ^+$ with $x<p^2$, then
\[v_p(\tb_1(x))\geq -2,\]
and if $1<i\leq p$ and $x\in \Zp$, then
\begin{align*}
    v_p(\tb_i(x)) &\geq \begin{cases}
        (i-1)p-i & \text{if } p\nmid x-i+1\\
        (i-1)p-i-1 & \text{if } p\mid x-i+1
    \end{cases}.
\end{align*}
\end{lemma}  

\begin{proof}
    The case $i=1$ follows from Definition \ref{def:tbi}. For $i>1$, since the image of $\gp$ lies in $\Zp^{\times}$, we have
    \[v_p(\tb_i(x))\geq (i-1)p-2i+1-v_p((i-1)!)+v_p((ip-p-1)!)\geq (i-1)p-i-1-v_p((i-1)!).\]
\end{proof}

We further approximate the $\tb_i$'s using generalized $p$-adic gamma functions $\Gamma_{p^2}$ for $s=2$ \cite[Section 3]{con97}. The advantage of $\gpp$ over $\Gamma_p$ is that its Mahler coefficient has better $p$-adic bounds. For integers in our range i.e. $1\leq a<4p^2$, $\Gamma_{p^2}=\Gamma_{p^{\infty}}$, so $\Gamma_{p^2}$ is already as good as it can get in terms of convergence. The proof of Theorem 3.18 (Functional Equation) in \cite{con97} gives the following, using the fact that $\ZZ^+$ is dense in $\Zp$.

\begin{thm}[{\cite[Theorem 3.18]{con97}}]
    \begin{align}
        \Gamma_{p^2}(px) &= \sum_{i\geq 0} -p(x-ip)\tb_{i+1}(x+i) \label{eq:gp1}\\
        \Gamma_{p^2}(px+1) &= \sum_{i\geq 0} px\tb_{i+1}(x+i). \label{eq:gp2}
    \end{align}    
\end{thm}


Adding (\ref{eq:gp1}) and (\ref{eq:gp2}) gives
\[\Gamma_{p^2}(px) + \Gamma_{p^2}(px+1) = p^2\sum_{i\geq 1} i\tb_{i+1}(x+i), \]
equivalently,
\[\frac{\Gamma_{p^2}(px) + \Gamma_{p^2}(px+1)}{p^2} = \sum_{i\geq 1} i\tb_{i+1}(x+i)\]
as continuous functions on $\Zp$. This motivates the following definition.


\begin{defn}\label{def:gi}
    Define $g_1$, $g_2$, $g_3$, and $g_4$ by
    \begin{align*}
        g_1(x) &=\frac{\gpp(px+1)}{px}\\
        g_2(x)&=\frac{\Gamma_{p^2}(xp+1) + \Gamma_{p^2}(xp)}{p^2}\\
        g_3(x)&=-\frac{(p^2-1)!(x-p)}{2}\binom{xp-1}{p^2-1}\left(\frac{\Gamma_{p^2}((x-p)p+1)+\Gamma_{p^2}((x-p)p)}{p^3}\right) \\
        g_4(x)&=\frac{((p^2-1)!)^2(x-p)(x-2p)}{3!}\binom{xp-1}{p^2-1}\binom{xp-p^2-1}{p^2-1}\left(\frac{\Gamma_{p^2}((x-2p)p+1)+\Gamma_{p^2}((x-2p)p)}{p^4}\right).
    \end{align*}
    Thus, $xg_1$, $g_2$, $g_3$, and $g_4$ are continuous functions on $\Zp$.
\end{defn}

These approximate the $b(a)$'s in the following sense.

\begin{lemma}
    For $s=0,1,2,3$,
    \[g_{s+1}(x) = \sum_{i\geq s} \binom{i}{s} \tb_{i+1}(x+i).\]
    In particular, the following hold mod $p^{4p-6}$.
    \begin{align*}
        g_1(x)& \equiv \tb_1(x)+\tb_2(x+1)+\tb_3(x+2)+\tb_4(x+3)\\
        g_2(x)& \equiv \tb_2(x+1) + 2\tb_3(x+2) + 3\tb_4(x+3)\\
        g_3(x)& \equiv \tb_3(x+2)+3\tb_4(x+3)\\
        g_4(x)& \equiv \tb_4(x+3).
    \end{align*}
\end{lemma}

\begin{proof}
    The cases $s=0$ and 1 are discussed above. For $s=2$ or 3, replace $x$ in (\ref{eq:gp1}) and (\ref{eq:gp2}) by $x-p$ and $x-2p$, respectively, to get expressions in terms of $\tb_i$, then use the fact that
    \[\tb_{i+1}(x+1) = \frac{(x-(i-1)(p+1))!}{(x-i(p+1)+1)!\cdot i}\cdot p^{p-2}\tb_i(x).\]
    Lemma \ref{lem:order-bound} gives the mod $p^{4p-6}$ statement, since $\tb_i\equiv 0\mod p^{4p-6}$ if $i>4$. 
\end{proof}

Thus, the better convergence properties of the generalized $p$-adic gamma function comes at the cost of a less precise approximation.

\begin{ques}
    The Artin-Hasse exponential is equal to $e^{\ell_F(X)}$ for a $p$-typical formal group law with $v_1=1$ and $v_2=0$. Compare the definitions of the Bernoulli numbers $\{b_k\}_{k\geq 1}$ (Definition \ref{def:bernoulli-numbers}) and the generalized $p$-adic gamma function $\Gamma_{p^{\infty}}$ (\ref{eq:generalized-gamma})
    \begin{align}
        \sum_{k\geq 1}b_k \frac{X^k}{k!} &= \log\frac{X}{e_F(X)} \label{eq:bk-def}\\
        \sum_{n\geq 0} (-1)^{n+1} \frac{\Gamma_{p^{\infty}}(n+1)}{n!}X^n &= (1+X+\cdots + X^{p-1})e^{\ell_F(X)-X}. \label{eq:gamma-def}
    \end{align}
    From the point of view of (\ref{eq:gp2}), $pab_{a(p-1)}$ is like $\Gamma_{p^{\infty}}(ap+1)$. The RHS of (\ref{eq:bk-def}) involves the logarithm and the difference between $x$ and $e_F(x)$, while the RHS of (\ref{eq:gamma-def}) involves the exponential and the difference between $\ell_F(X)$ and $X$. Is there a conceptual explanation as to why the generalized $p$-adic gamma function should appear in the story?
\end{ques}

\subsubsection{Mahler coefficients}\label{sec:mahler}

In this section, we will show that the Mahler coefficient (\ref{eq:sum-function}) is $0 \mod p^m$  for $m=2p-1$ and $3p\leq m\leq 4p-6$. Unless otherwise stated, we will work mod $p^{4p-6}$.
By expanding powers of $w$ in (\ref{eq:bv-in-terms-of-tb}), we may further break down $\ts_m(j)$ into
\begin{equation}\label{eq:ts-1234}
    \ts_m(j) = \ts_m(j,1) + v_1^{-p}v_2 \ts_m(j,2) + (v_1^{-p}v_2)^2 \ts_m(j,3)+ (v_1^{-p}v_2)^3 \ts_m(j,4)    
\end{equation}
where
\begin{align*}
    \ts_m(j,1) &= c_mp^j\binom{x+1}{j} v_1^{x+1}(\tb_1(x+1) + \tb_2(x+1) + \tb_3(x+1) + \tb_4(x+1))\\
    \ts_m(j,2) &= c_mp^{j+1}\binom{x+1}{j} v_1^x(\tb_2(x+1)+2\tb_3(x+1)+3\tb_4(x+1))\\
    \ts_m(j,3) &= c_mp^{j+2}\binom{x+1}{j} v_1^{x-1}(\tb_3(x+1)+3\tb_4(x+1))\\
    \ts_m(j,4) &= c_mp^{j+3}\binom{x+1}{j} v_1^{x-2}\tb_4(x+1).
\end{align*}
Since $v_1^x=(1+pv_{11})^x = \sum_{k\geq 0}\binom{x}{k}p^kv_{11}^k$, for $j\geq 1$ and $i=1,2,3,4$,
\begin{equation}\label{eq:ts-jik}
    \ts_m(j,i)= \sum_{k\geq 0} v_{11}^k \ts_m(j,k,i)\equiv \sum_{\substack{k\geq 0\\ j+k\leq m+1}}v_{11}^k\ts_m(j,k,i)\mod p^m
\end{equation}
where

\begin{align*}
    \ts_m(j,k,1) &= c_mp^{j+k}\binom{x+1}{j}\binom{x+1}{k} (\tb_1(x+1) + \tb_2(x+1) + \tb_3(x+1) + \tb_4(x+1))\\
    \ts_m(j,k,2) &= c_mp^{j+k+1}\binom{x+1}{j}\binom{x}{k} (\tb_2(x+1) + 2\tb_3(x+1) + 3\tb_4(x+1)),
\end{align*}
and similarly for $i=3$ and 4.
The congruence mod $p^m$ in (\ref{eq:ts-jik}) follows from Lemma \ref{lem:order-bound} for $i>1$ or $i=1$ and $j>1$. For $i=j=1$, we have also used the fact that $v_p\left(\binom{a+1}{j}\binom{a+1}{k}\right)\geq 1$ if $p\mid a+1$.

We first write $\ts_m(j,k,i)\mod p^{4p-6}$ in terms of the $g_i$'s (Definition \ref{def:gi}) and list the cases we need to consider in order to determine it mod $p^m$. We will use these to compute the Mahler coefficient (\ref{eq:sum-function}) for $m=2p-1$ and $3p\leq m\leq 4p-6$.
\begin{enumerate}
\item\label{sec:ts-jk1} $\bm{\ts_m(j,k,1)}$
\begin{align*}
    \ts_m(j,k,1)&\equiv c_mp^{j+k}\binom{x+1}{j}\binom{x+1}{k}\left(\tb_1(x+1)+\tb_2(x+1)+\tb_3(x+1)+\tb_4(x+1)\right)\\
    &\equiv c_mp^{j+k}\binom{x+1}{j}\binom{x+1}{k}\begin{multlined}[t]
        \left(g_1(x+1)-g_2(x+1)+g_2(x)+g_3(x+1)-2g_3(x)+g_3(x-1)\right. \\ \left.-g_4(x+1)+ 3g_4(x)-3g_4(x-1)+g_4(x-2)\right) 
    \end{multlined}
\end{align*}
By Lemma \ref{lem:mahler-diff}, $\ts_m(j,k,1)\equiv p^{j+k}(G_1+G_2+G_3+G_4)$
where
\begin{align*}
    G_1 &= c_m\binom{x+1}{j}\binom{x+1}{k}g_1(x+1)\\
    G_2 &= -c_{m+1}\binom{x}{j}\binom{x}{k}g_2(x) + c_m\left(\binom{x}{j-1}\binom{x+1}{k} + \binom{x}{j}\binom{x}{k-1}\right)g_2(x)\\
    G_3 &= \begin{multlined}[t]
        c_{m+2}\binom{x-1}{j}\binom{x-1}{k}g_3(x-1) -2c_{m+1}\left(\binom{x-1}{j-1}\binom{x}{k} + \binom{x-1}{j}\binom{x-1}{k-1}\right)g_3(x-1)\\
        +c_m\left(\binom{x-1}{j-2}\binom{x+1}{k} + 2\binom{x-1}{j-1}\binom{x}{k-1} + \binom{x-1}{j}\binom{x-1}{k-2} \right)g_3(x-1)
    \end{multlined}\\
    G_4 &= \begin{multlined}[t]
        -c_{m+3}\binom{x-2}{j}\binom{x-2}{k}g_4(x-2) + 3c_{m+2}\left(\binom{x-2}{j-1}\binom{x-1}{k} + \binom{x-2}{j}\binom{x-2}{k-1}\right)g_4(x-2)\\
        -3c_{m+1}\left(\binom{x-2}{j-2}\binom{x}{k} + 2\binom{x-2}{j-1}\binom{x-1}{k-1} + \binom{x-2}{j}\binom{x-2}{k-2} \right)g_4(x-2)\\
        +c_m\left(\binom{x-2}{j-3}\binom{x+1}{k} + 3\binom{x-2}{j-2}\binom{x}{k-1} + 3\binom{x-2}{j-1}\binom{x-1}{k-2} + \binom{x-2}{j}\binom{x-2}{k-3}\right)g_4(x-2)
    \end{multlined}
\end{align*}
By Lemma \ref{lem:order-bound}, to determine $\ts_m(j,k,1)\mod p^m$, it suffices to consider $j+k\leq m+1$, so $v_p((j+k)!)\leq v_p((m+1)!)$. We have the following cases.
\begin{enumerate}[label={(\roman*)}]
    \item\label{item:3p-1-1} If $j+k\geq m-p+3$, then $g_2$, $g_3$, and $g_4$ disappear.
    \item\label{item:3p-1-2} If $m-2p+4\leq j+k<m-p+3$, then $g_3$ and $g_4$ disappear and $v_p((j+k)!)\leq v_p((m-p+2)!)$.
    \item\label{item:3p-1-3} If $m-3p+5\leq j+k< m-2p+4$, then $g_4$ disappears and $v_p((j+k)!)\leq v_p((m-2p+3)!)$.
    \item\label{item:3p-1-4} If $j+k<m-3p+5$, then $v_p((j+k)!)\leq v_p((m-3p+4)!)$.
\end{enumerate}
When computing the Mahler coefficient for each $m$, we will apply Corollary \ref{cor:useful} to bound the $p$-adic valuation of the terms in $G_1$, $G_2$, $G_3$, and $G_4$ in each of these cases. 

\item\label{sec:ts-jk2} $\bm{\ts_m(j,k,2)}$
\begin{align*}
    \ts_m(j,k,2)&\equiv c_mp^{j+k+1}\binom{x+1}{j}\binom{x}{k}\left(\tb_2(x+1)+2\tb_3(x+1)+3\tb_4(x+1)\right)\\
    &\equiv c_mp^{j+k+1}\binom{x+1}{j}\binom{x}{k}\left(g_2(x)-2g_3(x)+2g_3(x-1)+3g_4(x)-6g_4(x-1)+3g_4(x-2)\right) \\
    &\equiv p^{j+k+1}(G_2+G_3+G_4)
\end{align*}
where
\begin{align*}
    G_2 &= c_m\binom{x+1}{j}\binom{x}{k}g_2(x)\\
    G_3 &= -2c_{m+1}\binom{x}{j}\binom{x-1}{k}g_3(x-1) + 2c_m\left(\binom{x}{j-1}\binom{x}{k} + \binom{x}{j}\binom{x-1}{k-1}\right)g_3(x-1)\\
    G_4 &= \begin{multlined}[t]
        3c_{m+2}\binom{x-1}{j}\binom{x-2}{k}g_4(x-2) -6c_{m+1}\left(\binom{x-1}{j-1}\binom{x-1}{k} + \binom{x-1}{j}\binom{x-2}{k-1}\right)g_4(x-2)\\
        +3c_m\left(\binom{x-1}{j-2}\binom{x}{k} + 2\binom{x-1}{j-1}\binom{x-1}{k-1} + \binom{x-1}{j}\binom{x-2}{k-2} \right)g_4(x-2)
    \end{multlined}
\end{align*}
By Lemma \ref{lem:order-bound}, to determine $\ts_m(j,k,2)\mod p^m$, it suffices to consider $j+k+1\leq m-p+2$, so $v_p((j+k)!)\leq v_p((m-p+2)!)$. We have the following cases.
\begin{enumerate}[label={(\roman*)}]
    \item\label{item:3p-2-1} If $j+k+1\geq m-2p+4$, then $g_3$ and $g_4$ disappear.
    \item\label{item:3p-2-2} If $m-3p+5\leq j+k+1< m-2p+4$, then $g_4$ disappears and $v_p((j+k)!)\leq v_p((m-2p+3)!)$.
    \item\label{item:3p-2-3} If $j+k+1<m-3p+5$, then $v_p((j+k)!)\leq v_p((m-3p+4)!)$.
\end{enumerate}

\item\label{sec:ts-jk3} $\bm{\ts_m(j,k,3)}$
\begin{align*}
    \ts_m(j,k,3) &\equiv c_m p^{j+k+2} \binom{x+1}{j}\binom{x-1}{k}\left(\tb_3(x+1)+3\tb_4(x+1)\right)\\
    &\equiv c_m p^{j+k+2} \binom{x+1}{j}\binom{x-1}{k}\left(g_3(x-1) - 3g_4(x-1)+3g_4(x-2) \right)\\
    &\equiv p^{j+k+2}(G_3+G_4)
\end{align*}
where
\begin{align*}
    G_3 &= c_m\binom{x+1}{j}\binom{x-1}{k}g_3(x-1)\\
    G_4 &= -3c_{m+1}\binom{x}{j}\binom{x-2}{k}g_4(x-2) + 3c_m\left(\binom{x}{j-1}\binom{x-1}{k} + \binom{x}{j}\binom{x-2}{k-1} \right)g_4(x-2).
\end{align*}
By Lemma \ref{lem:order-bound}, to determine $\ts_m(j,k,3)\mod p^m$, it suffices to consider $j+k+2\leq m-2p+3$, so $v_p((j+k)!)\leq v_p((m-2p+3)!)$. We have the following cases.
\begin{enumerate}[label={(\roman*)}]
    \item\label{item:3p-3-1} If $j+k+2\geq m-3p+5$, then $g_4$ disappears.

    \item\label{item:3p-3-2} If $j+k+2<m-3p+5$, then $v_p((j+k)!)\leq v_p((m-3p+4)!)$.
\end{enumerate}

\item\label{sec:ts-jk4} $\bm{\ts_m(j,k,4)}$
\begin{align*}
    \ts_m(j,k,4) &\equiv c_m p^{j+k+3}\binom{x+1}{j}\binom{x-2}{k}\tb_4(x+1)\\
    &\equiv c_m p^{j+k+3}\binom{x+1}{j}\binom{x-2}{k}g_4(x-2).
\end{align*}
By Lemma \ref{lem:order-bound}, to determine $\ts_m(j,k,4)\mod p^m$, it suffices to consider $j+k+3\leq m-3p+4$, so $v_p(j!)\leq v_p((m-3p+4)!)$.
\end{enumerate}

\paragraph{Toolbox}

Here we list a set of tools that will be used repeatedly to bound $p$-adic valuations of Mahler coefficients.

\begin{defn}\label{def:k-off}
    We say a polynomial $f(x) = a_dx^d + a_{d-1} x^{d-1} + \ldots + a_0\in \Zp[x]$ is $k$-off if $v_p(a_i)\geq i-k$ for all $0\leq i\leq d$.
\end{defn}

\begin{lemma}\label{lem:mahler_coef}
    Let $k\geq 0$. If $f(x) = a_dx^d + a_{d-1} x^{d-1} + \ldots + a_0\in \Zp[x]$ is a $k$-off polynomial, then 
    \[v_p(c_m(f))\geq v_p(m!)+m-k.\]
\end{lemma}

\begin{proof}
    If $m>d$, then $c_m=0$. Suppose $m\leq d$.
    Since $f$ is a polynomial, we use the standard algorithm to obtain the coefficients of its Mahler expansions: kill the leading coefficient by subtracting a multiple of an element in the Mahler basis to obtain a polynomial of lower degree, and repeat until there is nothing left. 

    Throughout, $*$ will be a placeholder for some element of $\Zp\subseteq W(L)$, so $v_p(*)\geq 0$. The leading term of $f$ has degree $d$ with coefficient $a_d$, so we subtract $a_d\binom{x}{d}$.
    \begin{align*}
        f(x) - d!a_d\binom{x}{d} &= f(x) - a_{d} x(x-1)\cdots (x-d+1) =\sum_{j=0}^{d-1}(a_j + *a_{d})x^j.
    \end{align*}
    The leading term now has degree $d-1$, so we use $\binom{x}{d-1}$ to kill it.
    \begin{align*}
        &f(x) - d!a_d\binom{x}{d} - (d-1)!(a_{d-1} + *a_{d})\binom{x}{d-1}= \sum_{j=0}^{d-2}(a_j + (*a_{d-1} + *a_{d}))x^j.
    \end{align*}
    Continuing this way, we get
    \begin{align*}
        f(x) - d!a_d\binom{x}{d} - \ldots - m!(a_m + *(a_{m+1} +\ldots + a_{d}))\binom{x}{m}= \sum_{j=0}^{m-1}(a_j + (*a_{m} + \ldots + *a_{d}))x^j, 
    \end{align*}
    so 
    \[c_m(f)=m!(a_m + (*a_{m+1} +\ldots + *a_{d})),\]
    giving the desired bound on the $p$-adic valuation.
\end{proof}

In \cite{con97}, Conrad bounds the $p$-adic valuations of the Mahler coefficients $\gamma_{p^2}(m)$ of $\gpp$ (Notation \ref{ntn:basic}).
\begin{thm}[{\cite[Theorem 3.24]{con97}}]\label{thm:conrad}
    If $m\equiv r\mod p^3$ with $0\leq r<p^3$, then
    \[v_p(\gamma_{p^2}(m))\geq (p^2+p-2)\lfloor m/p^3\rfloor + v_p(r!).\]
    In particular, if $m<p^3$, then
    $v_p(\gamma_{p^2}(m))\geq v_p(m!)$.
\end{thm}

\begin{cor}\label{cor:mahler-poly-gp2}
    Let $m$ and $r$ be integers with $0\leq m< p^2$. If $f$ is a $k$-off polynomial, then
    \[v_p\left(c_m\left(f(x)\gpp(px+r)\right)\right)\geq v_p(m!)+m-k.\]
\end{cor}

\begin{proof}
    Since $\gpp(x)=\sum_{n\geq 0} \gamma_{p^2}(n)\binom{x}{n}$, we have
    \[f(x)\gpp(px+r) = \sum_{n\geq 0}\gamma_{p^2}(n)f(x)\binom{px+r}{n},\]
    so
    \[c_m \left(f(x)\gpp(px+r)\right) = \sum_{n\geq 0} \gamma_{p^2}(n)d_m^n\]
    where $d_m^n = c_m \left(f(x)\binom{px+r}{n}\right)$. Since $f(x)\binom{px+r}{n}$ is a $\Zp$-valued function of the form $h(x)/n!$ for some $k$-off polynomial $h$, $v_p(d_m^n)\geq \max\{v_p(m!)+m-k-v_p(n!),0\}$ by lemma \ref{lem:mahler_coef}. If $n<p^3$, then $v_p(\gamma_{p^2}(n))\geq v_p(n!)$ by Theorem \ref{thm:conrad}, so $v_p(\gamma_{p^2}(n) d_m^n)\geq v_p(m!)+m-k$. If $n\geq p^3$, $v_p(\gamma_{p^2}(n) d_m^n)\geq v_p(\gamma_{p^2}(n)) \geq p^2+p-2\geq  v_p(m!)+m-k$ since $m<p^2$.
\end{proof}

We specialize this to bound the $p$-adic valuations of the terms in $\ts_m(j,k,i)$.
\begin{cor}\label{cor:useful}
    Let $0\leq m<p^2$. If either
    \begin{itemize}
        \item[(i)] $i=1$, $j\geq 1$, $k\geq 0$, $a=b=1$ or
        \item[(ii)] $2\leq i\leq 4$, $j,k\geq 0$, $-2\leq a, b\leq 1$,
    \end{itemize}
    then
    \[v_p\left(c_m\binom{x+a}{j}\binom{x+b}{k}g_i(x+2-i) \right)\geq v_p(m!)+m-(j+k+i-2)-v_p(j!)-v_p(k!)-i.\]
\end{cor}

\begin{proof}
    Recall the definition of the $g_i$'s (Definition \ref{def:gi}). In both cases $(i)$ and $(ii)$, $\binom{x+a}{j}\binom{x+b}{k}g_i(x+2-i)$ is a sum of functions of the form 
    \[\frac{h(x)}{j!k!p^i}\gpp(px+r)\]
    where $h$ is a $(j+k+i-2)$-off polynomial. Thus, Corollary \ref{cor:mahler-poly-gp2} gives the desired $v_p$ bounds.
\end{proof}

\paragraph{The case $m=2p-1$}\label{sec:mahler-2p-1}
We now compute the Mahler coefficient (\ref{eq:sum-function}) for $m=2p-1$. By Lemma \ref{lem:order-bound}, $\tb_i$ disappears for $i\geq 4$ (i.e. $\tb_i\equiv 0\mod p^m$), so we need only consider $\tb_1$, $\tb_2$, and $\tb_3$. We show the following.

\begin{prop}\label{prop:2p-1-0}
    \quad
    \begin{itemize}
        \item[(1)] If $j\neq 1$, $2$, $p$, $p+1$, or $2p$, then $\ts_m(j) \equiv 0\mod p^m$.
        \item[(2)] $\ts_m(1) + \ts_m(p) \equiv 0\mod p^m$.
        \item[(3)] $\ts_m(2) + \ts_m(p+1) + \ts_m(2p) \equiv 0\mod p^m$.
    \end{itemize}
    In particular, the Mahler coefficient (\ref{eq:sum-function}) is $0\mod p^m$.
\end{prop}

\begin{proof}
    By Lemma \ref{lem:order-bound}, $\ts_m(j) \equiv \ts_m(j,1) + v_1^{-p}v_2 \ts_m(j,2) + (v_1^{-p}v_2)^2\ts_m(j,3)\mod p^m$ where $\ts_m(j,i)$ is given in (\ref{eq:ts-jik}). Since $\ts_m(j,k,3)\equiv 0\mod p^m$ if $j+k+2>m-2p+3=2$, the proposition follows by combining Lemmas \ref{lem:2p-1-1} and \ref{lem:2p-1-2} below.
\end{proof}

\begin{lemma}\label{lem:2p-1-1}
    Let $j\geq 1$ and $k\geq 0$ with $j+k\leq m+1$.
    \begin{enumerate}[label={(\arabic*)}]
        \item\label{item:2p-1-1} If $(j,k)\neq (2,0),(p+1,0),(2p,0),(1,1),(1,p),(p,1)$, or $(p,p)$, then $\ts_m(j,k,1)\equiv 0\mod p^m$.
        \item\label{item:2p-1-2} $\ts_m(1,1,1)+\ts_m(p,1,1)\equiv 0\mod p^m$.
        \item\label{item:2p-1-3} $\ts_m(1,p,1)+\ts_m(p,p,1)\equiv 0\mod p^m$.
        \item\label{item:2p-1-4} $\ts_m(2,0,1) + \ts_m(p+1,0,1)+\ts_m(2p,0,1) \equiv 0\mod p^m$.
    \end{enumerate}
    In particular, 
    \begin{enumerate}[label={(\arabic*)}]
        \item If $j\neq 1,2,p,p+1$, or $2p$, then $\ts_m(j,1)\equiv 0\mod p^m$.
        \item $\ts_m(1,1) + \ts_m(p,1) \equiv 0\mod p^m$.
        \item $\ts_m(2,1)+\ts_m(p+1,1)+\ts_m(2p,1)\equiv 0\mod p^m$.
    \end{enumerate}
\end{lemma}

\begin{proof}
    We first consider the cases in \ref{sec:ts-jk1} for $(j,k)$ not equal to any of the forbidden pairs in \ref{item:2p-1-1} above. Since $j+k\leq m+1=2p$, we have $v_p(j!)+v_p(k!)\leq 1$.
    \begin{enumerate}[label={(\roman*)}]
        \item If $j+k\geq m-p+3$, then $g_2$, $g_3$, and $g_4$ disappear.
        \item If $m-2p+4\leq j+k<m-p+3\leq p+2$, then $g_3$ and $g_4$ disappear.
        \item If $1\leq j+k<m-2p+4$, then $g_4$ disappears and $(j,k)=(1,0)$, so $v_p(j!)+v_p(k!)=0$.
    \end{enumerate}
    In each of these cases, we apply Corollary \ref{cor:useful} to get that the $p$-adic valuation of each of the terms in $G_1$, $G_2$, and $G_3$ is $\geq m-(j+k)$.

    For \ref{item:2p-1-2}, \ref{item:2p-1-3} and \ref{item:2p-1-4}, applying Corollary \ref{cor:useful}, Lemma \ref{lem:order-bound}, and the formula (\ref{eq:mahler_coeff}) gives the following.
    \begin{itemize}
        \item If $j+k=2$, then $G_1$, $G_2$, and the terms of $G_3$ corresponding to $c_{m+2}$ and $c_{m+1}$ have $p$-adic valuation $\geq m-(j+k)$. So,
        \begin{align*}
            \ts_m(2,0,1) &\equiv \begin{multlined}[t]
                c_mp^2g_3(x-1)\equiv c_mp^2\tb_3(x+1)\equiv p^2 \binom{2p}{2}\tb_3(2p+2) + mp^2 \tb_3(2)\\ \equiv mp^2 \cdot \frac{(2p-1)!}{2} p^{2p-5} \equiv -\frac{1}{2}p^{2p-2}\mod p^{2p-1}
            \end{multlined}\\
            \ts_m(1,1,1) &\equiv \begin{multlined}[t]
                2c_mp^2g_3(x-1)\equiv 2c_mp^2\tb_3(x+1)\equiv -p^{2p-2}\mod p^{2p-1}
            \end{multlined}
        \end{align*}
        
        \item If $(j,k)=(p+1,0)$, $(1,p)$, or $(p,1)$, then $G_1$ and the first term of $G_2$ have $p$-adic valuation $\geq m-(j+k)$. So,
        \begin{align*}
            \ts_m(p+1,0,1) &\equiv \begin{multlined}[t]
                c_m p^{p+1}\binom{x}{p}g_2(x)\equiv c_m p^{p+1}\binom{x}{p}\tb_2(x+1)\equiv (-1)^{m-p}\binom{m}{p} \ev_p\\ \equiv \ev_p\equiv p^{2p-2}\mod p^{2p-1}
            \end{multlined}\\
            \ts_m(1,p,1) &\equiv c_mp^{p+1}\binom{x}{p} \tb_2(x+1) \equiv p^{2p-2}\mod p^{2p-1}\\
            \ts_m(p,1,1) &\equiv\begin{multlined}[t]
                c_mp^{p+1} \binom{x+1}{p}g_2(x)\equiv c_mp^{p+1} \binom{x+1}{p}\tb_2(x+1) = p^{p+1}(p+1)\tb_2(p+1)\\ \equiv (p+1)p^{2p-2}\equiv p^{2p-2}\mod p^{2p-1}.
            \end{multlined} 
        \end{align*}
        For $(j,k) =(1,p)$ and $(p,1)$, we have used the fact that $v_p(1!)+v_p((p-1)!)=0$ and $v_p((p-1)!)+v_p(1!)=0$, respectively.

        \item If $(j,k)=(2p,0)$ or $(p,p)$, 
        \begin{align*}
            \ts_m(2p,0,1) &\equiv  c_mp^{2p}\binom{x+1}{2p}g_1(x+1)\equiv \ev_{2p-1} \equiv -\frac{1}{2}p^{2p-2}\mod p^{2p-1}\\
            \ts_m(p,p,1) &\equiv \begin{multlined}[t]
                c_m p^{2p}\binom{x+1}{p}^2 g_1(x+1)\equiv c_m p^{2p}\binom{x+1}{p}^2 \tb_1(x+1)= -\binom{2p-1}{p-1}\ev_{p-1} +\ev_{2p-1}\\
                = p^{2p}\left(-\binom{2p-1}{p-1}\tb_1(p) + \binom{2p}{p}^2\tb_1(2p)\right) \equiv p^{2p-2} \left(\binom{2p-1}{p-1} - \frac{1}{2}\binom{2p}{p}^2\right)\\ \equiv -p^{2p-2}\mod p^{2p-1}.
            \end{multlined} 
        \end{align*}
    \end{itemize}
    Adding these give \ref{item:2p-1-2}, \ref{item:2p-1-3}, and \ref{item:2p-1-4}.
\end{proof}

The proof for $\ts_m(j,k,2)$ is much easier since it only involves $\tb_2$ and $\tb_3$ which have higher $p$-adic valuations.
\begin{lemma}\label{lem:2p-1-2}
    Let $j\geq 1$ and $k\geq 0$ with $j+k\leq m+1$.
    \begin{enumerate}[label={(\arabic*)}]
        \item If $(j,k)\neq (1,0), (p,0)$, then $\ts_m(j,k,2)\equiv 0\mod p^m$.
        \item $\ts_m(1,0,2) + \ts_m(p,0,2) \equiv 0\mod p^m$.
    \end{enumerate}
    In particular, 
    \begin{enumerate}[label={(\arabic*)}]
        \item If $j\neq 1$ or $p$, then $\ts_m(j,2)\equiv 0\mod p^m$.
        \item $\ts_m(1,2) + \ts_m(p,2) \equiv 0\mod p^m$.
    \end{enumerate}
\end{lemma}

\begin{proof}
    We consider the cases in \ref{sec:ts-jk2}. 
    Since $j+k+1\leq m-p+2\leq p+1$, we have $v_p((j+k)!)\leq 1$.
    \begin{enumerate}[label={(\roman*)}]
        \item If $j+k+1\geq m-2p+4=3$, then $g_3$ disappears. By Corollary \ref{cor:useful}, if $j$, $k<p$, then $v_p(G_2)\geq m-(j+k+1)$. Otherwise, $(j,k)=(p,0)$ and by Lemma \ref{lem:order-bound},
        \begin{align*}
            \ts_m(p,0,2) &\equiv c_m p^{p+1}\binom{x+1}{p}\tb_2(x+1) \equiv (-1)^{m-p}\binom{m}{p} \ev_p \\
            &\equiv p^{p+1}(p+1)\tb_2(p+1) \equiv p^{2p-2}\mod p^m.
        \end{align*}

        \item If $j+k+1=2$, then $(j,k)=(1,0)$ and $v_p(G_2)\geq m-(j+k+1)$. By Lemma \ref{lem:order-bound},
            \begin{align*}
                \ts_m(1,0,2) &\equiv c_mp^2(x+1) (-2\tb_3(x+2)+2\tb_3(x+1))\\
                &\equiv -2 c_{m+1} p^2x\tb_3(x+1) + 2c_mp^2\tb_3(x+1)\\
                &\equiv -2(-1)^m(m+1)p^2\tb_3(2) + 2(-1)^{m-1}mp^2\tb_3(2) \\
                &\equiv -2p^2\tb_3(2)\equiv -p^{2p-2}\mod p^m.
            \end{align*}
    \end{enumerate}
\end{proof}

\paragraph{The case $3p\leq m\leq 4p-6$}\label{subsec:mahler-3p}
We now compute the Mahler coefficient (\ref{eq:sum-function}) for $m$ in the range $3p\leq m\leq 4p-6$. For $m$ in this range, $\tb_i$ disappears for $i\geq 5$. This turns out to be much simpler than the case $m=2p-1$ since we don't have to pair together different $j$'s. We will show that the Mahler coefficient (\ref{eq:sum-function}) is $0\mod p^m$ by showing that $\ts_m(j) \equiv 0\mod p^m$ for all $j\geq 1$. 

\begin{prop}\label{prop:3p-0}
    If $3p\leq m\leq 4p-6$, then $\ts_m(j) \equiv 0\mod p^m$ for $1\leq j\leq m+1$. In particular, the Mahler coefficient (\ref{eq:sum-function}) is $0\mod p^m$.
\end{prop}

\begin{proof}
    This follows from (\ref{eq:ts-1234}) and (\ref{eq:ts-jik}) by combining Lemmas \ref{lem:3p-1}, \ref{lem:3p-2}, \ref{lem:3p-3}, and \ref{lem:3p-4} below.
\end{proof}

\begin{lemma}\label{lem:3p-1}
    Let $j\geq 1$ and $k\geq 0$ with $j+k\leq m+1$. Then
    $\ts_m(j,k,1)\equiv 0\mod p^m$, hence $\ts_m(j,1)\equiv 0\mod p^m$.
\end{lemma}

\begin{proof}
    We consider the cases in \ref{sec:ts-jk1}. Since $j+k< m+2\leq 4p-4$, we have $v_p((j+k)!)\leq 3$.
    \begin{enumerate}[label={(\roman*)}]
        \item If $j+k\geq m-p+3$, then $g_2$, $g_3$, and $g_4$ disappear.
        \item If $m-2p+4\leq j+k<m-p+3\leq 3p-3$, then $g_3$ and $g_4$ disappear and $v_p((j+k)!)\leq 2$.
        \item If $m-3p+5\leq j+k< m-2p+4\leq 2p-2$, then $g_4$ disappears and $v_p((j+k)!)\leq 1$.
        \item If $j+k<m-3p+5\leq p-1$, then $v_p((j+k)!)=0$.
    \end{enumerate}
    In each of these cases, we apply Corollary \ref{cor:useful} to get that the $p$-adic valuation of each of the terms in $G_1$, $G_2$, $G_3$, and $G_4$ is $\geq m-(j+k)$.
\end{proof}

\begin{lemma}\label{lem:3p-2}
    Let $j\geq 1$ and $k\geq 0$ with $j+k+1\leq m+1$. Then
    $\ts_m(j,k,2)\equiv 0\mod p^m$, hence $\ts_m(j,2)\equiv 0\mod p^m$.
\end{lemma}

\begin{proof}
    We consider the cases in \ref{sec:ts-jk2}. Since $j+k+1< m-p+3\leq 3p-3$, we have $v_p((j+k)!)\leq 2$. following cases.
    \begin{enumerate}[label={(\roman*)}]
        \item If $j+k+1\geq m-2p+4$, then $g_3$ and $g_4$ disappear.
        \item If $m-3p+5\leq j+k+1< m-2p+4$, then $g_4$ disappears and $v_p((j+k)!)\leq 1$.
        \item If $j+k+1<m-3p+5\leq p-1$, then $v_p((j+k)!)=0$.
    \end{enumerate}
    In each of these cases, we apply Corollary \ref{cor:useful} to get that the $p$-adic valuation of each of the terms in $G_2$, $G_3$, and $G_4$ is $\geq m-(j+k+1)$.
\end{proof}

\begin{lemma}\label{lem:3p-3}
    Let $j\geq 1$ and $k\geq 0$ with $j+k+2\leq m+1$. Then
    $\ts_m(j,k,3)\equiv 0\mod p^m$, hence $\ts_m(j,3)\equiv 0\mod p^m$.
\end{lemma}

\begin{proof}
    We consider the cases in \ref{sec:ts-jk3}. Since $j+k+2<m-2p+4\leq 2p-2$, we have $v_p((j+k)!)\leq 1$.
    \begin{enumerate}[label={(\roman*)}]
        \item If $j+k+2\geq m-3p+5$, then $g_4$ disappears.
        \item If $j+k+2<m-3p+5\leq p-1$, then $v_p((j+k)!)=0$.
    \end{enumerate}
    In each of these cases, we apply Corollary \ref{cor:useful} to get that the $p$-adic valuation of each of the terms in $G_3$ and $G_4$ is $\geq m-(j+k+2)$.
\end{proof}

\begin{lemma}\label{lem:3p-4}
    Let $j\geq 1$ and $k\geq 0$ with $j+k+3\leq m+1$. Then
    $\ts_m(j,k,4)\equiv 0\mod p^m$, hence $\ts_m(j,4)\equiv 0\mod p^m$.
\end{lemma}

\begin{proof}
    From \ref{sec:ts-jk4}, $j+k+3<m-3p+5\leq p-1$, so $v_p(j!)=v_p(k!)=0$. Thus, by Corollary \ref{cor:useful},
    \begin{align*} 
        v_p\ts_m(j,k,4)\geq v_p(m!)+m-(j+k+2)+j+k+3-v_p(j!)-v_p(k!)-4\geq m.
    \end{align*}
\end{proof}

\subsubsection{Error terms}\label{sec:error}

Our goal is to show that the sum (\ref{eq:sum-breakdown}) cannot be $0\mod p^m$ simultaneously for all $m$. This sum is approximated by the Mahler coefficient (\ref{eq:sum-function}), which was shown in the previous section to be $0\mod p^m$. Thus, (\ref{eq:sum-breakdown}) is congruent mod $p^m$ to the error terms (\ref{eq:error-terms})
\[E_m= (\ref{eq:sum-breakdown}) - (\ref{eq:sum-function}) = \sum_{j=1}^{m+1} (-1)^{j+1}(S_m(j)-\ts_m(j)).\]
In this section, we will compute the error terms $E_m$ for $m=2p-1$ and $3p\leq m\leq 4p-6$. We will show that for $m=2p-1$, forcing $E_m$ to vanish mod $p^m$ imposes a restriction on $v_1$ and $v_2$.

By Lemmas \ref{lem:bbv} and \ref{lem:order-bound}, we have the following relations mod $p^{4p-6}$
\begin{align}
    S_m(1) &\equiv S_m'(1)-p^{p-2}a_0(1)-p^{2p-3}a_1(1)-p^{3p-4}a_2(1)\label{eq:s1}\\
    S_m(2) &\equiv S_m'(2)-p^{2p-3}a_1(2)-p^{3p-4}a_2(2)\label{eq:s2}\\
    S_m(3) &\equiv S_m'(3)-p^{3p-4}a_2(3)\label{eq:s3}\\
    S_m(j) &\equiv S_m'(j) \quad \textrm{if} \quad j\geq 4\label{eq:s4}
\end{align}
where
\begin{equation}\label{eq:setup-aij}
    a_i(j) = p^j(-1)^{m-i}\binom{m}{i}\binom{i+1}{j}\sigma b(i+1).
\end{equation}
Note that we have restricted $m\leq 4p-6$ so that $a_3$ does not appear above by the valuataion bounds from Lemma \ref{lem:order-bound}.
Moreover, since $b$ and $\bv$ agree except possibly at the points 0, 1 or 2 (Lemma \ref{lem:bbv}), 
\begin{equation}\label{eq:ssj}
    S_m'(j)\equiv \ts_m(j)-A_j\mod p^{4p-6}
\end{equation}
where 
\begin{equation*}
    A_j=(-1)^m f(0) + (-1)^{m-1}\binom{m}{1} f(1) + (-1)^{m-2} \binom{m}{2}f(2)
\end{equation*}
with
\begin{equation*}
    f(x) = p^j\binom{x+1}{j}(\bv_2(x+1)+\bv_3(x+1) +\bv_4(x+1)).
\end{equation*}
Thus,
\begin{equation}\label{eq:mahler-error}
    S_m(j)\equiv \ts_m(j) - A_j - B_j
\end{equation}
where $B_j = p^{p-2}a_0(j)+p^{2p-3}a_1(j)+p^{3p-4}a_2(j)$. Note that $a_i(j)=0$ if $i+1<j$, $f(0)=0$ if $j\geq 2$, $f(1)=0$ if $j\geq 3$, and $f(2)=0$ if $j\geq 4$. So, if $j\geq 4$, the error terms $-A_j-B_j$ vanish and
\begin{align}\label{eq:ss4}
    S_m(j) &\equiv S_m'(j) \equiv \ts_m(j)\mod p^{4p-6}.
\end{align} 
Thus, the error terms $E_m$ only involves the first few $j$'s.

\paragraph{The case $m=2p-1$}\label{sec:2p-1}
We now compute the error terms for $m=2p-1$, where $\tb_i$ disappears if $i\geq 4$. We will show in Proposition \ref{prop:v2-2p-1} that forcing $E_m$ to be $0\mod p^m$ imposes the condition that $v_p(s)=p-1$.

By (\ref{eq:s3}), (\ref{eq:s4}), (\ref{eq:mahler-error}), and (\ref{eq:ss4}), $S_m(j) \equiv \ts_m(j)\mod p^m$ if $j\geq 3$, where we have used the fact that $f(2)\equiv 0 \mod p^m$ since $\tb_2(3) = \tb_3(3)=0$. In fact, the following shows that it is also true for $j=2$, so the error terms come only from $j=1$ i.e.
\[E_m\equiv S_m(1)-\ts_m(1)\mod p^m.\]

\begin{lemma}
    \[S_m(2) \equiv \ts_m(2)\mod p^m.\]
\end{lemma}

\begin{proof}
    By (\ref{eq:s2}) and (\ref{eq:ssj}),
    \[S_m(2) \equiv \ts_m(2) - A_2-B_2 \equiv \ts_m(2)- (-1)^{m-1} m f(1) -p^{2p-3}a_1(2) \mod p^m\]
    where 
    \[a_1(2) = p^2(-1)^{m-1} m\sigma b_1(2) = p^2(-1)^{m-1} m \sigma(v_1)^2 \tb_1(2) = (-1)^m m\frac{(2p-1)!}{2}\sigma(v_1)^2\]
    and 
    \[f(1) \equiv p^2 \bv_3(2) = p^2w^2\tb_3(2)) \equiv p^{2p-3}\frac{(2p-1)!}{2}w^2 \mod p^m.\]
    Since $w^2-\sigma(v_1)^2\equiv 0 \mod p$, 
    \begin{align*}
        -A_2-B_2\equiv (-1)^m m p^{2p-3}\frac{(2p-1)!}{2}(w^2-\sigma(v_1)^2) \equiv 0 \mod p^m,
    \end{align*}
    thus $S_m(2)\equiv \ts_m(2)\mod p^m$.
\end{proof}

\begin{lemma}
    \begin{multline}\label{eq:s1-2p-1}
        (-1)^m(S_m(1)-\ts_m(1))\equiv p^{p-1} v_2v_1^{-p}(p-1)! - p^{2p-2}v_1 -2p^{2p-2}v_2v_1^{1-p}\\
        +p^{p-2}(p-1)!(v_1-\sigma(v_1)) - p^{2p-3}(v_1^2-\sigma(v_1)^2) \mod p^m.
    \end{multline}
    The terms have valuations $\geq p-1$, $2p-2$, $2p-2$, $p-1$, and $2p-2$, respectively.
\end{lemma}

\begin{proof}
    Working mod $p^m$, by (\ref{eq:s1}) and (\ref{eq:mahler-error}), $S_m(1) \equiv \ts_m(1) -A_1-B_1\mod p^m$ where
    \begin{align*}
        A_1 &\equiv (-1)^mf(0) +(-1)^{m-1} mf(1)\\
        B_1 &\equiv p^{p-2}a_0(1) + p^{2p-3}a_1(1).
    \end{align*}
    We have
    \begin{align*}
        a_0(1) &= p(-1)^m \sigma(v_1)\tb_1(1) = (-1)^m(p-1)!\sigma(v_1)\\
        a_1(1) &= p(-1)^{m-1}2m \sigma(v_1)^2 \tb_1(2) = (-1)^m p^{-1}m(2p-1)! \sigma(v_1)^2
    \end{align*}
    and
    \begin{align*}
        f(0) &\equiv p(\bv_2(1) + \bv_3(1)) = p(w\tb_2(1) + v_1^{-1}w^2\tb_3(1)) \\f(1) &\equiv 2p\bv_3(2) = 2pw^2\tb_3(2),
    \end{align*}
    so
    \begin{align*}
        (-1)^m(S_m(1)-\ts_m(1))&\equiv p^{p-2}(p-1)!(w-\sigma(v_1)) + v_1^{-1}w^2\frac{(2p-1)!}{p!}p^{2p-2} + p^{2p-4}(2p-1)!m(w^2-\sigma(v_1)^2)\\
        &\equiv p^{p-2}(p-1)!(w-\sigma(v_1)) - p^{2p-2}v_1 - p^{2p-3}(w^2-\sigma(v_1)^2)
    \end{align*}
    Expanding out $w$ gives (\ref{eq:s1-2p-1}).
\end{proof}

We obtain a condition for (\ref{eq:sum-breakdown}) to vanish mod $p^m$.
\begin{prop}\label{prop:v2-2p-1}
    The sum (\ref{eq:sum-breakdown}) is $0\mod p^m$ if and only if $s = p^{p-1}v_1^{-p}(-1+pv_{22})$ for some $v_{22}\in W(L)$. In particular, $v_p(s)=p-1$.
\end{prop}

\begin{proof}
    The sum (\ref{eq:sum}) is $0\mod p^m$ if and only if  $E_m=S_m(1)-\ts_m(1)$, given in (\ref{eq:s1-2p-1}), is $0\mod p^m$. Since the 2nd, 3rd, and 5th terms in (\ref{eq:s1-2p-1}) have valuation $\geq 2p-2$, the sum of the 1st and 4th terms must be $0\mod p^{2p-2}$ i.e.
    \[p^{p-2}(p-1)!(pv_2v_1^{-p} + v_1 - \sigma(v_1)) \equiv 0 \mod p^{2p-2}.\]
    Equivalently,
    \[pv_2v_1^{-p} + v_1 - \sigma(v_1)\equiv 0 \mod p^p.\]
    So, 
    \[v_2=-\frac{v_1^p(v_1-\sigma(v_1))}{p} + p^{p-1}v_{21}\]
    for some $v_{21}\in W(L)$, hence
    \begin{align*}
        (-1)^m (S_m(1)-\ts_m(1)) &\equiv p^{2p-2}(p-1)!v_{21}v_1^{-p} - p^{2p-3}\left(v_1^2-\sigma(v_1)^2 +pv_1+2pv_2v_1^{1-p} \right)\mod p^{2p-1}
    \end{align*}
    Since $v_1\equiv 1\mod p$, $\sigma(v_1)\equiv v_1^p\equiv v_1\mod p$, so
    \begin{align*}
        v_1^2-\sigma(v_1)^2 +pv_1+2pv_2v_1^{1-p} &\equiv p\left(\frac{(v_1+\sigma(v_1))(v_1-\sigma(v_1))}{p} +v_1+2v_1\cdot v_2v_1^{-p} \right)\\
        &\equiv p\left(\frac{2v_1(v_1-\sigma(v_1))}{p} +v_1+2v_1\cdot v_2v_1^{-p} \right)\\
        &\equiv p\left(2v_1p^{p-1}v_{21} v_1^{-p} + v_1 \right)\equiv pv_1 \mod p^2,
    \end{align*}
    Thus,
    \begin{align*}
        (-1)^m(S_m(1)-\ts_m(1))\equiv -p^{2p-2}v_{21}v_1^{-p} - p^{2p-2}v_1\equiv 0 \mod p^{2p-1}
    \end{align*}
    if and only if $v_{21}v_1^{-p} + v_1\equiv 0 \mod p$ i.e. $v_{21} = -1 + pv_{22}$ for some $v_{22}$. This gives
    \begin{align*}
        v_2 + \frac{v_1^p(v_1-\sigma(v_1))}{p} = p^{p-1}v_{21} = p^{p-1}(-1+pv_{22})\\
        w = v_1 + pv_2v_1^{-p} = \sigma(v_1) + p^pv_1^{-p}(-1+pv_{22})\\
        s = \frac{w-\sigma(v_1)}{p} = p^{p-1}v_1^{-p}(-1+pv_{22}).
    \end{align*}
\end{proof}

\paragraph{The case $3p\leq m\leq 4p-6$}\label{sec:3p}
We now compute the error terms for $m$ in the range $3p\leq m\leq 4p-6$, so $\tb_i$ disappears if $i\geq 5$. The restriction $v_p(s)=p-1$ obtained from the case $m=2p-1$ above implies that $S_m(3)\equiv \ts_m(3)\mod p^{4p-6}$ (Lemma \ref{lem:error-s3}). Together with (\ref{eq:ss4}), this gives $S_m(j) \equiv \ts_m(j)\mod p^m$ if $j\geq 3$, so the error terms come from $j=1$ and 2 i.e.
\[E_m=(S_m(1)-\ts_m(1))-(S_m(2)-\ts_m(2)).\]

\begin{lemma}\label{lem:error-s3}
    \[S_m(3)\equiv \ts_m(3)\mod p^{4p-6}.\]
\end{lemma}

\begin{proof}
    Since $f(0)=f(1)=0$ for $j=3$, by (\ref{eq:mahler-error}), 
    \[S_m(3)\equiv \ts_m(3) +(-1)^{m-1}\binom{m}{2}f(2) - p^{3p-4}a_2(3)\]
    where 
    \[a_2(3) = p^3(-1)^{m-2}\binom{m}{2}\frac{(3p-1)!}{3!}\frac{\sigma(v_1)^3}{p^3}\]
    and
    \[f(2)\equiv p^3\bv_4(3)=p^3w^3\tb_4(3)\mod p^{4p-6}.\]
    Since $v_p(s)=p-1$,
    \begin{align*}
        (-1)^mS_m(3)\equiv (-1)^m\ts_m(3) +p^{3p-1}\binom{m}{2}\frac{(3p-1)!}{3!}\frac{w^3-\sigma(v_1)^3}{p^3} \equiv (-1)^m\ts_m(3)\mod p^{4p-6}.
    \end{align*}
\end{proof}

\begin{lemma}\label{lem:error-s2}
    For $3p\leq m\leq 4p-6$,
    \begin{equation}\label{eq:s2-3p}
        (-1)^m(S_m(2)-\ts_m(2))\equiv p^{2p-1}m\frac{(2p-1)!}{2}\left(\frac{w^2-\sigma(v_1)^2}{p^2} \right) + mp^2v_1^{-1}w^3\tb_4(2)\mod p^{4p-6}.
    \end{equation}
    where both terms have valuation $3p-2 + v_p(m)$. 
\end{lemma}

\begin{proof}
    We have
    \[S_m(2)\equiv \ts_m(2)+(-1)^mmf(1) + (-1)^{m-1}\binom{m}{2}f(2) - p^{2p-3}a_1(2) - p^{3p-4}a_2(2)\mod p^{4p-6}\]
    where 
    \begin{align*}
        f(1) &= p^2(\bv_3(2)+\bv_4(2)) = p^2(w^2\tb_3(2) + v_1^{-1}w^3\tb_4(2))\\
        f(2) &= 3p^2\bv_4(3) = 3p^2w^3\tb_4(3).
    \end{align*}
    Combining these with the expression (\ref{eq:setup-aij}) for $a_i(j)$ gives (\ref{eq:s2-3p}).
\end{proof}

\begin{lemma}\label{lem:error-s1}
    For $3p\leq m\leq 4p-6$,
    \begin{multline}\label{eq:s1-3p}
        (-1)^m(S_m(1)-\ts_m(1))\equiv p^{p-1}(p-1)!\left(\frac{w-\sigma(v_1)}{p}\right) + p^{2p-2}m(2p-1)!\left(\frac{w^2-\sigma(v_1)^2}{p^2} \right) \\
        -pv_1^{-1}w^2\tb_3(1) - pv_1^{-2}w^3\tb_4(1) + 2mpv_1^{-1}w^3\tb_4(2)\mod p^{4p-6}
    \end{multline}
    where the terms have valuation $2p-2$, $3p-3+v_p(m)$, $2p-2$, $3p-3$, $3p-3+v_p(m)$, respectively.  
\end{lemma}

\begin{proof}
    We have
    \begin{multline*}
        S_m(1)\equiv \ts_m(1)+ (-1)^{m+1}\left(f(0) - mf(1)+\binom{m}{2}f(2)\right) -p^{p-2}a_0(1) -p^{2p-3}a_1(1) - p^{3p-4}a_2(1)\mod p^{4p-6}
    \end{multline*}
    where 
    \begin{align*}
        f(0) &\equiv p(w\tb_2(1) + v_1^{-1}w^2\tb_3(1) + v_1^{-2}w^3\tb_4(1))\\
        f(1) &\equiv 2p(w^2\tb_3(2) + v_1^{-1}w^3\tb_4(2))\\
        f(2) &\equiv 3pw^3\tb_4(3).
    \end{align*}
    Combining these with the expression (\ref{eq:setup-aij}) for $a_i(j)$ gives (\ref{eq:s1-3p}).
\end{proof}

Thus, the error terms are given by
\begin{equation}\label{eq:error-3p}
    (-1)^mE_m=(\ref{eq:s1-3p}) - (\ref{eq:s2-3p}).
\end{equation}

\subsubsection{Failure}\label{sec:failure}
We now show that $E_m$, hence the sum (\ref{eq:sum-breakdown}) cannot be $0\mod p^m$ simultaneously for $m=2p-1$ and $3p\leq m\leq 3p+d-1$. Here $d=v_p(D)$ where $D$ is the binomial difference $\binom{3p-1}{p-1}-\binom{2p-1}{p-1}$. This means that the sequence $\{c(a)\}_{a\geq 1}$ in (\ref{eq:seq3}) cannot satisfy the congruences associated to the polynomial $xe_1^m$ simultaneously for all $m\leq 3p+d-1$, thus completing the proof of Proposition \ref{prop:v1-1}, hence of Theorem \ref{thm:gkc-fail}.

Since $p\geq 11$, we have $3p+3\leq 4p-6$. Suppose by contradiction that there exists a sequence $\{c(a)\}_{a\geq 1}$ with $v_1\equiv 1\mod p$ such that $E_m\equiv 0\mod p^m$ for $m=2p-1$ and $3p\leq m\leq 3p+d-1$ simultaneously. By Proposition \ref{prop:v2-2p-1}, the condition $E_m\equiv 0\mod p^m$ for $m=2p-1$ forces $s=p^{p-1}v_1^{-p}(-1+pv_{22})$; in particular, $v_p(s)=p-1$. For $3p\leq m\leq 4p-6$, $E_m$ is given by (\ref{eq:error-3p}). Considering the $p$-adic valuations of the terms in Lemmas \ref{lem:error-s2} \ref{lem:error-s1}, we see that in order to have $E_{3p+1}\equiv 0\mod p^{3p-3}$, we must have
\[p^{p-1}(p-1)!s- pv_1^{-1}w^2\tb_3(1)\equiv 0\mod p^{3p-3}.\]
Applying the condition in Proposition \ref{prop:v2-2p-1}, this is equivalent to
\[v_{22} = \frac{1}{p}\left(1-v_1^{p-1} \sigma(v_1)^2\binom{2p-1}{p-1} \right) + p^{p-2}v_{23}\]
for some $v_{23}\in W(L)$. Equivalently,
\[v_{22} = \frac{1}{p}\left(1-v_1^{p-1} \sigma(v_1)^2\binom{2p-1}{p-1} \right) + p^{p-2}v_1^pv_{24}\]
for some $v_{24}\in W(L)$,
so
\[w = v_1+pv_2v_1^{-p}= \sigma(v_1) + p^p \left(-v_1^{-1}\sigma(v_1)^2\binom{2p-1}{p-1} + p^{p-1}v_{24} \right)\]
and
\[s = \frac{w-\sigma(v_1)}{p}= p^{p-1}\left(-v_1^{-1}\sigma(v_1)^2\binom{2p-1}{p-1} + p^{p-1}v_{24} \right).\]

We finally assemble the proof of Proposition \ref{prop:v1-1}.
\begin{proof}[Proof of Proposition \ref{prop:v1-1}]
    Let 
    \begin{align*}
        C &=v_1^{-1}\sigma(v_1)^3(p-1)!\binom{2p-1}{p-1}D\\
        B &= v_1^{-2}\sigma(v_1)^3 \left(\frac{3p+1}{2}\binom{3p-1}{p-1} - 2p\binom{2p-1}{p-1}^2 \right)\\
        T_m &= v_{24} + B+ (2-p)mC,
    \end{align*}
    so $T_{m+1} = T_m + (2-p)C$.
    
    By (\ref{eq:s1-3p}) and (\ref{eq:s2-3p}), for $3p\leq m\leq 4p-6$,
    \begin{align*}
        (-1)^m\frac{S_m(1)-\ts_m(1)}{p^{3p-3}(p-1)!}\mod p^{m-3p+3} &\equiv v_{24} + B + 2mC \\
        (-1)^m\frac{S_m(2)-\ts_m(2)}{p^{3p-3}(p-1)!}\mod p^{m-3p+3} &\equiv pmC \\
        (-1)^m\frac{E_m}{p^{3p-3}(p-1)!}\mod p^{m-3p+3} &\equiv T_m.
    \end{align*}
    Thus, for $m$ in this range, $E_m \equiv 0\mod p^{m}$ if and only if $T_m\equiv 0\mod p^{m-3p+3}$.

    \begin{itemize}
        \item For $m=3p+1$, in order to have $T_{3p+1}\equiv 0\mod p^4$, we need
        \[v_{24} = -B -(2-p)(3p+1)C + p^4v_{25}\]
        for some $v_{25}$,
        so $T_{3p+1} = p^4v_{25}$.
        
        \item For $m=3p+2$, assuming $T_{3p+1}\equiv 0\mod p^4$, the condition that $T_{3p+2}\equiv 0\mod p^5$ becomes
        \[T_{3p+2} = T_{3p+1} + (2-p)C = p^4v_{25} + (2-p)C\equiv 0\mod p^5.\]
        By Wolstenholme's theorem, $d\geq 3$. If $d=3$, the first term has valuation $\geq 4$ while the second has valuation 3, so $v_p(T_{3p+2})= 3<5$ and we are done. If $d\geq 4$, then $T_{3p+2}\equiv 0 \mod p^5$ forces 
        \[v_{25} = \frac{p-2}{p^4}C + p v_{26},\]
        so $T_{3p+2} = p^5v_{26}\equiv 0\mod p^5$.
    
        \item For $m=3p+3$, assuming that $T_{3p+1}$ and $T_{3p+2}$ vanish mod $p^4$ and $p^5$, respectively, the condition that $T_{3p+3}\equiv 0\mod p^6$ becomes 
        \[T_{3p+3} = T_{3p+2} + (2-p)C = p^5v_{26} + (2-p)C\equiv 0\mod p^6.\]
        If $d=4$, $v_p(T_{3p+3}) = v_p(C)=4<6$ and we are done. If $d\geq 5$, this forces a condition on $v_{26}$ as before.
    
        \item Continuing inductively, assuming that $T_m\equiv 0\mod p^{m-3p+3}$ for $3p+1\leq m<3p+d-1$, if $d\leq p-5$, then 
        \[T_{3p+d-1} = p^{d+1} v_{2,d+2} + (2-p)C\]
        has valuation $d<d+2$, so $T_{3p+d-1}\not \equiv 0\mod p^{d+2}$.
    \end{itemize}
    
    Thus, if $d\leq p-5$, the sequence $\{c(a)\}_{a\geq 1}$ cannot satisfy the congruences associated to the polynomial $xe_1^m$ simultaneously for all $m\leq 3p+d-1$. This turns out to be sufficient.
    
    Indeed, it is known that for primes $p<10^{11}$, we have $d\leq 4$. If $p>10^{11}$, Lemma \ref{lem:vp-bound} below shows that $d\leq\lfloor0.08p\rfloor\leq p-5$. In particular, the sequence $\{c(a)\}_{a\geq 1}$ must fail the congruences associated to some polynomial $xe_1^m$ with $m\leq3p+\max\{4,\lfloor0.08p\rfloor\} -1 $. If the conjecture \cite{mci95} that $d<5$ is true, then $\{c(a)\}_{a\geq 1}$ must fail the congruences associated to some polynomial $xe_1^m$ with $m\leq 3p+3$.
\end{proof}

The following lemma, which bounds the $p$-adic valuation of $D$, is due to ChatGPT.
\begin{lemma}\label{lem:vp-bound}
    For primes $p>10^{11}$,  
    \[v_p\left(\binom{3p-1}{p-1} - \binom{2p-1}{p-1}\right) \leq \lfloor 0.08p \rfloor.\]
\end{lemma}

\begin{proof}
    By the binomial expansion, 
    \[3^{3p}=(1+2)^{3p}>\binom{3p}{p}2^{2p},\]
    so
    \[\binom{3p-1}{p-1} = \frac{1}{3}\binom{3p}{p}<\binom{3p}{p} < \left(\frac{27}{4}\right)^p.\]
    If $p>10^{11}$,
    \[p^{0.08} > 10^{0.88} = 7.5857\dots > \frac{27}{4},\]
    so 
    \[\binom{3p-1}{p-1}< \left(\frac{27}{4}\right)^p < p^{0.08p}.\]
    Thus, $d=v_p(D)\leq \lfloor 0.08p\rfloor$.
\end{proof}

\section{$\mathbb{E}_n$-orientations}\label{sec:en}

Since we have shown that a $p$-typical orientation on a homotopy commutative ring $R$ with $L_{K(1)}R\not \simeq 0$ cannot be $H_{\infty}$, it is natural to ask whether it can be $\mathbb{E}_n$ for some $n$. Using Johnson-Noel's obstruction \cite{jn10}, Carmeli-Luecke \cite{cl25} show that if $R$ has the additional structure of an $\Einf$-ring, then there does not exist a complex orientation on $R$ which is both 2-typical and $\mathbb{E}_5$ or $p$-typical and $\mathbb{E}_{2p+3}$ for odd primes $p\leq 13$. In fact, their proof implies a stronger result without the $\Einf$ assumption on $R$, which we state in Corollary \ref{cor:kiran}. 

For general primes $p\geq 11$, the proof of Theorem \ref{thm:gkc-fail} using the Ando-Hopkins-Rezk criterion shows that the obstruction to a $p$-typical orientation being $\Einf$ lies in finite degree. In this section, we use this to give a bound on $n$ for which there exist $p$-typical $\mathbb{E}_n$-orientations. Together with the result in \cite{cl25} for $p\leq 13$, this gives bounds on $n$ for all primes.

\begin{cor}[Corollary \ref{cor:en}]
    Let $R$ be a homotopy commutative ring with $L_{K(1)}R\not \simeq 0$. A complex orientation $MU_{(p)}\to R$ cannot be both $p$-typical and $\mathbb{E}_n$ for the following values of $p$ and $n$.
    \begin{itemize}
        \item $p=2$ and $n\geq 5$
        \item $2<p\leq 13$ and $n\geq 2p+3$
        \item $p>13$ and $n\geq 6p+2d-1$.
    \end{itemize}
\end{cor}
Here $d=v_p(D)$ is the $p$-adic valuation of the binomial difference
    \[D= \binom{3p-1}{p-1} - \binom{2p-1}{p-1}.\] 
\begin{rem}
    By Lemma \ref{lem:vp-bound}, $d\leq \max\{4,\lfloor 0.08p \rfloor\}$ and it is conjectured in \cite{mci95} that $d\leq 4$.
\end{rem}

We first recall some facts about $K(1)$-local $\mathbb{E}_n$-rings.
\begin{enumerate}[label={(\arabic*)}]
    \item\label{fact-1} There are operations $\theta_A:\pi_0A\to \pi_0A$ defined naturally for $K(1)$-local $\Einf$-rings such that the $p$th Adams operation is given by $\psi_A(x)=x^p+p\theta_A(x)$. If $A$ is even periodic, these extend to operations in nonzero degrees.

    \item\label{fact-2} There are operations $\theta_{n,A}:\pi_0A\to \pi_0(A/p^r)$ with $r=\lfloor \frac{n-1}{2}\rfloor$ defined naturally for $K(1)$-local $\mathbb{E}_n$-$K_p^{\wedge}$-algebras \cite[Theorem 6.1]{bhk24}. If $A$ is an $\Einf$-ring, $\theta_{n,A}$ is the composite of $\theta_A$ followed by the projection map
    \[\pi_0A\xrightarrow{\theta_A} \pi_0A \to \pi_0(A/p^r).\]

    \item\label{fact-3} If $A$ is a $K(1)$-local $\mathbb{E}_{2r+2}$-$K_p^{\wedge}$-algebra, then $\theta_{n,A}$ satisfies \cite[Proposition 4.2]{dl26}
    \begin{align*}
        \theta_{n,A}(x+y) &= \theta_{n,A}(x) + \theta_{n,A}(y) -\sum_{i=1}^{p-1}\frac{\binom{p}{i}}{p}x^iy^{p-i}\\
        \theta_{n,A}(xy) &= \theta_{n,A}(x)y^p + \theta_{n,A}(y)x^p + p\theta_{n,A}(x)\theta_{n,A}(y).
    \end{align*}
    In particular, $\theta_{n,A}(p^ax)\in \pi_*(A/p^r)$ is divisible by $p^{a-1}$.

    \item\label{fact-4} If $A$ is a $K(1)$-local $\Einf$-ring, $B$ a $K(1)$-local $\mathbb{E}_n$-$K_p^{\wedge}$-algebra, and $f:A\to B$ a map of $\mathbb{E}_n$-rings, then 
    \[f_*\theta_{n,A}= \theta_{n,B} f_*.\]
    Indeed, $f$ is given by the composite $A\to K_p^{\wedge}\otimes A \to B$ where the first map is a map of $K(1)$-local $\Einf$-rings and the second is a map of $K(1)$-local $\mathbb{E}_n$-$K_p^{\wedge}$-algebras. Thus, the first map commutes with $\theta$ and the second commutes with $\theta_{n,-}$.

    \item\label{fact-5} In \ref{fact-4}, suppose further that $\pi_0(A/p^r)\cong (\pi_0A)/p^r$. For example, this happens if $A$ is even or if $p$ is not a zero divisor in $A$ (e.g. if $A$ is Landweber exact). Then the following diagram commutes.
    \[\begin{tikzcd}
    	{\pi_0A} & {(\pi_0A)/p^r} \\
    	& {(\pi_0B)/p^r} \\
    	{\pi_0B} & {\pi_0(B/p^r)}
    	\arrow["{\theta_{n,A}}", from=1-1, to=1-2]
    	\arrow["{f_*}"', from=1-1, to=3-1]
    	\arrow["{f_*}", from=1-2, to=2-2]
    	\arrow[hook, from=2-2, to=3-2]
    	\arrow["{\theta_{n,B}}"', from=3-1, to=3-2]
    \end{tikzcd}\]
    In particular, if $x\in \pi_0A$, then $\theta_{n,B}f_*x\in (\pi_0B)/p^r$.
\end{enumerate}

To prove Corollary \ref{cor:en}, suppose that there exists a homotopy commutative ring $R$ with $L_{K(1)}R\not \simeq 0$ and an $\mathbb{E}_n$-map $\beta:MU_{(p)}\to R$ (where $r=\lfloor \frac{n-1}{2}\rfloor$) factoring through $BP$. In particular, $R$ is an $\mathbb{E}_n$-ring. By Lemma \ref{lem:can-assume}, we may replace $R$ by $L_{K(1)}(K_p\otimes R)$ and assume that $R$ is a $K(1)$-local $\mathbb{E}_n$-$K_p$-algebra, so that $\beta$ factors through a map $L_{K(1)}(K_p\otimes MU)\to R$ of $\mathbb{E}_n$-$K_p$-algebras, which we will also denote by $\beta$. As before, there exists an algebraically closed field $L$ of characteristic $p$ and a map of rings $\pi_0R\to L$, which induces a map of rings 
\[K_0^{\vee}MU_{(p)}\to \pi_0R\to L.\]
This lifts to a map of $\delta$-rings
\[K_0^{\vee}MU_{(p)} \to W(L) = \pi_0E_1(L),\]
hence a map of $\Einf$-$K_p$-algebras
\[f:L_{K(1)}(K_p\otimes MU_{(p)})\to E_1(L)=:E.\]

Since $\beta: MU\to R$ factors through $BP$, by Lemma \ref{lem:map-to-0-mod} below, the map $f_*:MU_*\to E_*/p^{r+1}$ factors through $BP_*$.

We can use $f$ as input to either the Johnson-Noel (JN) method as in \cite{cl25} or the Ando-Hopkins-Rezk (AHR) method as in Theorem \ref{thm:gkc-fail} to obtain a bound on $n$ for which $p$-typical orientations can be $\mathbb{E}_n$. These result in Corollaries \ref{cor:kiran} and \ref{cor:ahr-en} below, which combine to give Corollary \ref{cor:en}.

\paragraph*{The Johnson-Noel method}
For the JN method, since $f:MU\to E$ is an $\Einf$-map, there is a commutative diagram
\[\begin{tikzcd}
	& {MU_*} & {MU^{-\rho*}(BC_p)/\mathrm{tr}} \\
	{BP_*} & {E_*} & {E^{-\rho*}(BC_p)/\mathrm{tr}\cong E^*(BC_p)/\mathrm{tr}} \\
	& {E_*/p^{r+1}} & {E^*(BC_p)/\mathrm{tr},p^{r+1}} \\
	&& {E_*[[t]]/\langle p\rangle(t),t^{r(p-1)+1}}
	\arrow["{P_{C_p,MU}}", from=1-2, to=1-3]
	\arrow["{r_*}"', from=1-2, to=2-1]
	\arrow["{f_*}"', from=1-2, to=2-2]
	\arrow[from=1-3, to=2-3]
	\arrow[from=2-1, to=3-2]
	\arrow["{P_{C_p,E}}"', from=2-2, to=2-3]
	\arrow[two heads, from=2-2, to=3-2]
	\arrow[two heads, from=2-3, to=3-3]
	\arrow[from=3-2, to=3-3]
	\arrow[two heads, from=3-3, to=4-3]
\end{tikzcd}\]
where $P_{C_p,MU}$ and $P_{C_p,E}$ \cite{jn10} are the total power operations maps on $MU$ and $E$, $\mathrm{tr}$ is the transfer from nontransitive subgroups \cite{rez09}, and $t$ is induced by the universal coordinate on $MU_*$. The last row is well-defined since $P_{C_p,E}$ is a ring homomorphism modulo the transfer.
The projection to the bottom right comes from the fact that for a height 1 formal group law, $\langle p\rangle(t)\equiv \mathrm{unit}\cdot t^{p-1}\mod p$, so
\[E^*(BC_p)/\mathrm{tr},p^{r+1} \cong E_*[[t]]/\langle p\rangle(t),p^{r+1} \cong E_*[[t]]/\langle p\rangle(t),t^{(r+1)(p-1)}.\]

Consider $[\CC P^k]\in MU_{2k}$ where $k\neq p^i-1$. Following \cite{jn10}, \cite[Definition 4.2]{cl25} defines the \textit{$k$th JN-obstruction series of $f$}, denoted $\mathfrak{jn}_k^f$, to be the image of $[\CC P^k]\in MU_{2k}$ in $E^{-2k\rho}(BC_p)/\mathrm{tr}$ in the diagram above. Since $[\CC P^k]$ maps to 0 in $E_*/p^{r+1}$, it should map to 0 in the bottom right $E_*[[t]]/\langle p\rangle(t),t^{r(p-1)+1}$. Thus, showing the nonexistence of the $\mathbb{E}_n$-map $\beta:MU\to R$ amounts to finding a JN-obstruction which maps to a nonzero element in $E_*[[t]]/\langle p\rangle(t),t^{r(p-1)+1}$.

For primes $p\leq 13$, the proof of Theorem 4.12 in \cite{cl25} shows that the JN-obstructions $\mathfrak{jn}_d^f$ cannot all vanish in $E_*[[t]]/\langle p\rangle(t),t^{r(p-1)+1}$. Thus, their result can be strengthen to the following. 
\begin{cor}[{Corollary of \cite[Theorem 4.12]{cl25}}]\label{cor:kiran}
    For a homotopy commutative ring $R$ with $L_{K(1)}\not \simeq 0$, there does not exist a 2-typical $\mathbb{E}_5$-orientation, and there does not exist a $p$-typical $\mathbb{E}_{2p+3}$-orientation for odd primes $p\leq 13$.
\end{cor}

\paragraph*{The Ando-Hopkins-Rezk method}
Let $p\geq 11$. To apply the AHR method, we need the (logarithmic) Bernoulli numbers of $f$, which depend only on the logarithm.
The logarithm of the universal formal group law on $MU$ is given by
\[\ell_{MU}(x) = \sum_{k\geq 1} \frac{[\mathbb{C}P^{k-1}]}{k}x^k\]
with $[\mathbb{C}P^k]\in \pi_{2k}MU$. If $k$ is not of the form $p^i-1$, then $[\mathbb{C}P^k]$ maps to 0 mod $p^{r+1}$ in $\pi_{2k}E$. Thus, the logarithm on $E_*$ induced by $f$ is of the form
\[\ell_E(x) = \ell_F(x) + x^2p^{r+1}f_1(x) + x^p p^r f_2(x) + x^{p^2}p^{r-1} f_3(x) + O(x^{p^3})\]
where $f_1$, $f_2$, $f_3\in W(L)[[x]]$ and 
\[ \ell_F(x)= x + \ell_1x^p + \ell_2x^{p^2} + \cdots\]
is a $p$-typical logarithm with $\ell_1 = \frac{v_1}{p}$, $\ell_2=\frac{v_1^{p+1}+pv_2}{p^2}$ for some $v_1,v_2\in W(L)$. 

By Lemma \ref{lem:bk-bk'}, for $k<(4p+4)(p-1)$, the (logarithmic) Bernoulli numbers $b_k$ and $b_k^E$ corresponding to $\ell_F$ and $\ell_E$, respectively, are such that
\[b_k^E=b_k + p^{r-1} y_k\]
for some $y_k\in W(L)$. 
Since $c= (1-p)^{1/(p-1)}\equiv 1\mod p$, $1-c^k\equiv 0\mod p$, so the sequence 
\begin{equation}\label{eq:seq-en-11}
    \{(-1)^k(1-c^k)(1-p^{k-1}\sigma)b_k^E\}_{k\geq 1}
\end{equation}
agrees mod $p^r$ with the sequence
\begin{equation}\label{eq:seq-en-00}
    \{(-1)^k(1-c^k)(1-p^{k-1}\sigma)b_k\}_{k\geq 1}
\end{equation}
for $k$ in the range above.
Thus, for $m\leq \min\{r,4p-6\}$, the results of applying the sequences (\ref{eq:seq-en-11}) and (\ref{eq:seq-en-00}) to the polynomial $x^{p-1}(x^{p-1}-1)^m$, which has degree $(m+1)(p-1)$, are equivalent mod $p^m$. Since the map $MU_{(p)}\to E$ is $\Einf$, (\ref{eq:seq-en-11}) satisfies the generalized Kummer congruences. However, if $n= 6p+2d-1$ i.e. $r= 3p+d-1$, Propositions \ref{prop:v1-not-1} and \ref{prop:v1-1} show that (\ref{eq:seq-en-00}) cannot satisfy the congruences associated to the polynomial $x^{p-1}\left(\frac{x^{p-1}-1}{p}\right)^m$ simultaneously for all $m\leq 3p+d-1$. Thus, for $n=6p+2d-1$, the $\mathbb{E}_n$ map $\beta:MU\to R$ cannot exist.
\begin{cor}\label{cor:ahr-en}
    Let $p\geq 11$ and let $n=6p+2d-1$. If $R$ is a homotopy commutative ring with an $\mathbb{E}_n$-map $MU_{(p)} \to R$ classifying a $p$-typical formal group law, then $L_{K(1)}R\simeq 0$ (if $R$ admits the structure of an $\Einf$-ring, then $L_{K(h)}R\simeq 0$ for all $h\geq 1$).
\end{cor}

We now prove the lemmas promised above.
\begin{lemma}\label{lem:map-to-0-mod}
    Let $\beta:L_{K(1)}(K_p\otimes MU_{(p)})\to R$ be a map of $\mathbb{E}_n$-$K_p$-algebras. Suppose that there is a map of $\Einf$-$K_p$-algebras $f:L_{K(1)}(K_p\otimes MU_{(p)})\to E_1(L)$ for some algebraically closed field $L$ of characteristic $p$ such that the composite $K_0^{\vee}MU_{(p)}\to \pi_0R\to L$ factors through $f_*:K_0^{\vee}MU_{(p)} \to \pi_0E_1(L)$. If $x\in K_{2k}^{\vee}MU_{(p)}$ maps to 0 in $\pi_{2k}R$, then it maps to $0\mod p^{r+1}$ in $\pi_{2k}E_1(L)$. 
\end{lemma}

\begin{proof}
    Let $E\coloneqq E_1(L)$. Multiplying by $u^{-k}$, it suffices to prove the statement for $k=0$. Consider the commutative diagram
    \begin{equation}\label{diag:map-to}
        \begin{tikzcd}
        	& {\pi_0E} & \\
        	{K_0^{\vee}MU_{(p)}} & {\pi_0R} & {L = \pi_0E/p}
        	\arrow[from=1-2, to=2-3]
        	\arrow["f_*", from=2-1, to=1-2]
        	\arrow["\beta_*"', from=2-1, to=2-2]
        	\arrow[from=2-2, to=2-3]
        \end{tikzcd}
    \end{equation}
    If $x\in K_0^{\vee}MU_{(p)}$ is such that $\beta_*x=0\in \pi_0R$, then $x$ maps to $0\in L = \pi_0E/p$, so $f_*x = py$ for some $y\in \pi_0E=W(L)$. If $y=0$, we are done. Otherwise, let $d=v_p(y)< \infty$.

    Since $MU$ is even, facts \ref{fact-1} - \ref{fact-5} above show that $f_*\theta_{MU} = \theta_Ef_*$ and $\beta_*\theta_{MU}\equiv \theta_{n,R}\beta_*\mod p^r$. Since $\theta$ decreases $p$-adic valuation by 1, 
    \[f_*\theta_{MU}^{d+1}(x) = \theta_E^{d+1}(py)\]
    has valuation 0, so $\theta_{MU}^{d+1}(x)\in K_0^{\vee}MU_{(p)}$ maps to a nonzero element in $L$. By fact \ref{fact-5}, $\beta_*\theta_{MU}(x) = 0\in (\pi_0R)/p^r$, so $\beta_*\theta_{MU}(x)\in \pi_0R$ is divisible by $p^r$. Since $n>2r$, $R$ is an $\mathbb{E}_{2r}$-ring, so the properties of $\theta_{2r,R}$ in fact \ref{fact-3} hold in $\pi_0(R/p^{r-1})$. In particular, by induction, $\theta_{2r,R}(\beta_*\theta_{MU}^i(x))\in (\pi_0R)/p^{r-1}$ is divisible by $p^{\max\{r-i,0\}}$, hence so is $\beta_*\theta_{MU}^{i+1}(x)\in \pi_0R$. Thus, 
    $\beta_*\theta_{MU}^{d+1}(x)$
    is divisible by $p^{\max\{r-d,0\}}$ in $\pi_0R$. By commutativity of the diagram (\ref{diag:map-to}), $\beta_*\theta_{MU}^{d+1}(x)$ maps to a nonzero element in $L$, so $\max\{r-d,0\}=0$, thus $d\geq r$ and $f_*x \equiv 0 \mod p^{r+1}$ in $\pi_0E$.
\end{proof}

\begin{lemma}\label{lem:bk-bk'}
    Let $p\geq 7$ and $r\geq 1$. Let $\{b_k\}_{k\geq 1}$ and $\{b_k^E\}_{k\geq 1}$ be the (logarithmic) Bernoulli numbers associated to formal group laws over $W(L)$ corresponding to the logarithms 
    \begin{align*}
        \ell_F(x) &= x + \ell_1x^p + \ell_2 x^{p^2} + O(x^{p^3})\\
        \ell_E(x) &= \ell_F(x) + x^2p^{r+1}f_1(x) + x^p p^r f_2(x) + x^{p^2}p^{r-1} f_3(x) + O(t^{p^3}),
    \end{align*}
    where $f_1$, $f_2$, $f_3\in W(L)[[x]]$ and $v_p(\ell_1) \geq -1$, $v_p(\ell_2)\geq -2$. Then, for $k<(4p+4)(p-1)$,
    \[b_k^E = b_k + p^{r-1}y_k\]
    for some $y_k\in W(L)$.
\end{lemma}

\begin{proof}
    From the proof of Proposition \ref{prop:bk}, 
    $b_k^E = -(k-1)![t^k]q(t)^{-k}$
    where 
    \[q(t) = 1 + \ell_1t^{p-1} + \ell_2t^{p^2-1}+ tp^{r+1}f_1(t) + t^{p-1}p^rf_2(t) + t^{p^2-1}p^{r-1}f_3(t) + O(t^{p^3-1})\]
    By the binomial formula, $b_k^E = -(k-1)![t^k]q(t)^{-k}$ is the sum of terms of the form 
    \[T = (k-1)!\cdot M\cdot (\ell_1t^{p-1})^i(\ell_2t^{p^2-1})^j N t^s\]
    with $i(p-1)+j(p^2-1)+s = k$, where $M$ is a binomial coefficient which is an integer and $Nt^s$ are products of powers of terms in $q(t)$ other than $\ell_1t^{p-1}$ and $\ell_2t^{p^2-1}$. By definition of $\ell_E$ and $\ell_F$, $b_k$ is the sum of those terms with $s=0$. We claim that if $p\geq 7$ and $k<(4p+4)(p-1)$, the terms which differ from $b_k$, i.e. those with $s>0$, are divisible by $p^{r-1}$. Indeed, we have the following cases.
    \begin{itemize}
        \item If $Nt^s$ has a contribution from $f_3(t)$, then $s\geq p^2-1$, so $i(p-1)+j(p^2-1)\leq k-p^2+1$, hence $i+2j\leq \left\lfloor \frac{k-p^2+1}{p-1}\right\rfloor = \left\lfloor \frac{k}{p-1} \right\rfloor -p-1$. So,
        \begin{align*}
            v_p(T)&\geq v_p((k-1)!) -i-2j + r-1\\
            &\geq \left\lfloor \frac{k-1}{p}\right\rfloor + \left\lfloor \frac{k-1}{p^2} \right\rfloor -\left\lfloor \frac{k}{p-1} \right\rfloor +p+1+r-1\\
            &\geq \frac{k-1}{p}-1 + \frac{k-1}{p^2}-1 -\frac{k}{p-1} +p+1+r-1\\
            &= r+p-2+\frac{-p^2-k+1}{p^2(p-1)}>r+p-2-\frac{5(p+1)}{p^2}\\
            &> r-2 \quad \textrm{if $p\geq 3$}
        \end{align*}
        where we have used the fact that $k<(4p+4)(p-1)$ in the fourth row. 

        \item If $Nt^s$ has no contribution from $f_3(t)$ but has a contribution from $f_2(t)$, then $s\geq p-1$, so $i+2j\leq \left\lfloor \frac{k-p+1}{p-1} \right\rfloor = \left\lfloor \frac{k}{p-1} \right\rfloor -1$. As before,
        \begin{align*}
            v_p(T) &\geq v_p((k-1)!)-i-2j + r\\
            &\geq r-1+\frac{-p^2-k+1}{p^2(p-1)}> r-1-\frac{5(p+1)}{p^2}\\
            &> r-2 \quad \textrm{if $p\geq 7$}.
        \end{align*}

        \item If $Nt^s$ has no contribution from $f_2(t)$ and $f_3(t)$, then $s\geq 1$, $i+2j\leq \left\lfloor \frac{k-1}{p-1} \right\rfloor$, and 
        \begin{align*}
            v_p(T) &\geq v_p((k-1)!) -i-2j + r+1\\
            &\geq r-1 - \frac{k-1}{p^2(p-1)} > r-1 - \frac{4p^2-5}{p^2(p-1)}\\
            &> r-2 \quad \textrm{if $p\geq 5$}.
        \end{align*}
    \end{itemize}
    In all the cases above, $v_p(T)\geq r-1$ if $p\geq 7$, thus $b_k^E = b_k + p^{r-1}y_k$ for some $y_k\in W(L)$
\end{proof}

Motivated by the fact that Quillen's map $r:MU\to BP$ is not $\mathbb{E}_{2p+3}$ \cite{sen22} and the small prime results in \cite{cl25}, we end with the following conjecture of uniform bound on $n$.
\begin{conj}
    Let $R$ be a homotopy commutative ring with $L_{K(1)}R\not \simeq 0$. For $p>13$, there cannot exist $p$-typical $\mathbb{E}_{2p+3}$-orientations $MU_{(p)}\to R$.
\end{conj}

\appendix

\begin{appendices}
    \section{List of values}\label{sec:list-of-values}

    List of values for the $p$-adic gamma function.
    \begin{align*}
        &\gp(p) = -(p-1)!\\
        &\gp(2p) = \frac{(2p-1)!}{p}\\
        &\gp(-p) = -\frac{1}{(p-1)!}\\
        &\gp(-2p) = \frac{1}{(2p-1)\cdots(p+1)(p-1)!}
    \end{align*}
    
    List of values for the $\tb_i$'s.
    \begin{align*}
        &\tb_1(1) = -\frac{1}{p}\gp(p) = \frac{(p-1)!}{p}\\
        &\tb_1(2) = -\frac{(2p-1)!}{2p^2}\\
        &\tb_2(1) = -(p-1)!p^{p-3} \\
        &\tb_2(p+1) = -(p-1)! p^{p-3}\gp(p^2)\equiv p^{p-3} \mod p^{p-2}\\
        &\tb_3(1) = -(2p-1)\cdots(p+1)p^{2p-3} = -(p-1)!\binom{2p-1}{p-1}p^{2p-3}\\
        &\tb_3(2) = \frac{(2p-1)!}{2}p^{2p-5} = \frac{p^{2p-4}}{2}((p-1)!)^2\binom{2p-1}{p-1}\\
        &\tb_4(1) = -\frac{p^{3p-4}}{2} (3p+1)(3p-1)\cdots (2p+1) = -\frac{p^{3p-4}}{2} (3p+1)(p-1)!\binom{3p-1}{p-1}\\
        &\tb_4(2) = \frac{(3p)!}{3!}p^{3p-7} \frac{1}{(p-1)!}  = p^{3p-4} ((p-1)!)^2\binom{3p-1}{p-1}\binom{2p-1}{p-1}\\
        &\tb_4(3) = -\frac{(3p-1)!}{3!}p^{3p-7}
    \end{align*}
\end{appendices}

%% file: main.bbl
\begin{thebibliography}{99}

\bibitem{ahr06}
Matthew Ando, Michael~J. Hopkins, and Charles Rezk,
\emph{Multiplicative orientations of $KO$-theory and of the spectrum of topological modular forms},
2006.

\bibitem{bal22}
William Balderrama,
\emph{Algebraic theories of power operations},
J. Topol. \textbf{16} (2023), no.~4, 1543--1640.


\bibitem{bhk24}
D.~Lukas~B. Brantner, Jeremy Hahn, and Ben Knudsen,
\emph{The Lubin--Tate theory of configuration spaces: I},
J. Topol. \textbf{17} (2024), no.~4, Paper No.~e70000, 69~pp.

\bibitem{bsy22}
Robert Burklund, Tomer~M. Schlank, and Allen Yuan,
\emph{The chromatic Nullstellensatz},
to appear in Annals of Mathematics,
\url{https://arxiv.org/abs/2207.09929}.

\bibitem{cl25}
Shachar Carmeli and Kiran Luecke,
\emph{Tate-valued characteristic classes II: Applications},
2025.

\bibitem{con97}
Keith Conrad,
\emph{$p$-Adic gamma functions},
doctoral thesis, Harvard University, 1997.

\bibitem{dl26}
Sanath~K. Devalapurkar and Ishan Levy,
\emph{Ramification in $\mathbf{E}_n$-algebras},
2026,
\href{https://arxiv.org/abs/2610.33754}{arXiv:2610.33754}.

\bibitem{elk}
Noam Elkies,
\emph{The power series for the inverse function of $y(1-y)^t$},
\url{https://people.math.harvard.edu/~elkies/Misc/catalan.pdf}.


\bibitem{gh04}
P.~G. Goerss and M.~J. Hopkins,
\emph{Moduli spaces of commutative ring spectra},
London Mathematical Society Lecture Note Series, Cambridge University Press, 2004, pp.~151--200.

\bibitem{hahn22}
Jeremy Hahn,
\emph{On the Bousfield classes of $H_\infty$-ring spectra},
2022.

\bibitem{hop98}
Michael~J. Hopkins,
\emph{$K(1)$-local $E_{\infty}$ ring spectra},
1998,
\url{https://people.math.rochester.edu/faculty/doug/otherpapers/knlocal.pdf}.

\bibitem{jn10}
Niles Johnson and Justin Noel,
\emph{For complex orientations preserving power operations, $p$-typicality is atypical},
Topology and its Applications \textbf{157} (2010), no.~14, 2271--2288.

\bibitem{joy85}
Andr{\'e} Joyal,
\emph{$\delta$-anneaux et vecteurs de Witt},
CR Math. Rep. Acad. Sci. Canada \textbf{7} (1985), no.~3, 177--182.

\bibitem{law18}
Tyler Lawson,
\emph{Secondary power operations and the Brown--Peterson spectrum at the prime 2},
Annals of Mathematics \textbf{188} (2018), no.~2, 513--576.

\bibitem{lur18}
Jacob Lurie,
\emph{Elliptic cohomology II: Orientations},
2018,
\url{https://www.math.ias.edu/~lurie/}.

\bibitem{mci95}
Richard~J. McIntosh,
\emph{On the converse of Wolstenholme's theorem},
Acta Arith. \textbf{71} (1995), no.~4, 381--389.

\bibitem{mil82}
Haynes Miller,
\emph{Universal Bernoulli numbers and the $S^1$-transfer},
in \emph{Current trends in algebraic topology, Part 2 (London, Ont., 1981)},
CMS Conf. Proc., vol.~2, Amer. Math. Soc., Providence, RI, 1982, pp.~437--449.

\bibitem{rav84}
Douglas~C. Ravenel,
\emph{Localization with respect to certain periodic homology theories},
Amer. J. Math. \textbf{106} (1984), no.~2, 351--414,
\href{https://doi.org/10.2307/2374308}{doi:10.2307/2374308}.

\bibitem{Rez06}
Charles Rezk,
\emph{The units of a ring spectrum and a logarithmic cohomology operation},
Journal of the American Mathematical Society \textbf{19} (2006), 969--1014.

\bibitem{rez09}
Charles Rezk,
\emph{The congruence criterion for power operations in Morava $E$-theory},
2009,
\href{https://arxiv.org/abs/0902.2499}{arXiv:0902.2499 [math.AT]}.

\bibitem{sen22}
Andrew Senger,
\emph{The Brown--Peterson spectrum is not $\mathbb{E}_{2(p^2+2)}$ at odd primes},
Adv. Math. \textbf{458} (2024), Paper No.~109996, 33~pp.

\bibitem{sul74}
Dennis Sullivan,
\emph{Genetics of homotopy theory and the Adams conjecture},
Ann. of Math. (2) \textbf{100} (1974), no.~1, 1--79.

\bibitem{wiki_lagrange}
Wikipedia contributors,
\emph{Lagrange inversion theorem},
Wikipedia, the free encyclopedia, 2023,
\url{https://en.wikipedia.org/w/index.php?title=Lagrange_inversion_theorem&oldid=1148952663},
accessed May~12, 2023.

\end{thebibliography}
